\documentclass[a4paper,11pt]{article}
\usepackage{stmaryrd}
\usepackage{amsmath,amssymb,amsfonts}
\usepackage[UTF8]{ctex}
\usepackage[T1]{fontenc}\usepackage{stmaryrd}
\usepackage{graphicx}\usepackage{subcaption}
\usepackage{mathrsfs}
\usepackage[english]{babel}
\usepackage{amsmath}\usepackage{bm}
\usepackage{amsthm}
\usepackage{amssymb}
\usepackage{enumerate}
\usepackage{xspace}
\usepackage{euscript}
\usepackage{graphicx}\usepackage{epstopdf}
\usepackage{amscd}
\usepackage{epsfig}
\usepackage{tabularx}
\usepackage{color}
\renewcommand{\interleave}{\vert\!\vert\!\vert}
\newcommand{\divg}{\mathrm{div}}

        \newtheorem{lemma}{Lemma}[section]
        
        \newtheorem{theorem}[lemma]{Theorem}
         \newtheorem{corollary}[lemma]{Corollary}
        \newtheorem{definition}[lemma]{Definition}
        \newtheorem{remark}[lemma]{Remark}
        
        \numberwithin{equation}{section}
\title{Convergence of $hp$-version interior penalty discontinuous Garlerkin  method for second-order elliptic interface   eigenvalue problem
\thanks{Supported by the National Natural Science Foundation of China under Grants 12361084 and 12001130.}}
\author{Jiayu Han \thanks{Guizhou Normal University, Guiyang 550025, China. ({\tt hanjiayu@gznu.edu.cn, hanjiayu126@126.com})} 
}
\date{}
\begin{document}
\maketitle

\begin{abstract}
  We analyze an $hp$-version interior penalty discontinuous
  Galerkin (IPDG) method for a second-order  elliptic interface eigenvalue
  problem.
  % Since solutions of interface problems generally exhibit only limited
  % piecewise  regularity, we work under an $H^{1+r}$-regularity,
  % $0<r<1/2$, of the solution on the whole domain. 
  For the source problem,  when  the solution belongs to $H^{1+r}$ with $r>1/2$, 
  we obtain $hp$-version error bounds on mild polyhedral meshes, which are optimal in $h$ on such meshes and optimal in $p$ on conforming simplicial meshes;
  for solutions of low regularity $H^{1+r}$
   with $0<r<1/2$, we prove $hp$-convergence of the method and derive an optimal $h$-version error estimate.
   This convergence result, combined with a
  new {$hp$-version discrete compactness} property of the 
  discontinuous Galerkin spaces,  establishes the $hp$-convergence of the discrete eigenpairs.  Numerical experiments report some 
  convergence phenomena and exhibit exponential convergence under $p$-refinement for 
  analytic solutions.
\end{abstract}

\section{Introduction}
% Eigenvalue problems for second-order elliptic operators with piecewise
% smooth coefficients arise in a wide range of applications in science
% and engineering, including the vibration analysis of composite
% materials, the computation of band structures in photonic crystals and
% semiconductor quantum dots, waveguide and cavity mode calculations in
% multi-layer media, and acoustic scattering by obstacles with
% multi-material inclusions. 
% It is well known that the discontinuity of
% the coefficient and the geometry of the interface severely limit the
% global regularity of the eigenfunctions.
%  typically one can only assert
% $H^{1+r}$-regularity with $r\in(0,1/2)$
% \cite{grisvard1985,dauge,costabel,bonito}.

% Consequently, eigenvalue approximations based on
% $H^1$-conforming finite element methods require interface-fitted
% meshes, and their convergence rates are governed by this limited
% regularity, which makes the design and analysis of a priori and a
% posteriori estimates delicate; we refer to
% \cite{BabuskaOsborn1991,ChenZou1998} and the references therein.

Over the past few decades, {discontinuous Galerkin} (DG) methods have
established themselves as a flexible and robust alternative to
conforming finite elements for problems with low regularity and complex
solution features
\cite{arnold,bonnet,brezzi,cangiani2017hp,cockburn2000,houston-schwab-suli2002, li,karakashian,prudhomme}.
Since the discrete spaces are fully discontinuous, DG methods admit
totally nonconforming meshes with hanging nodes, mixed element shapes,
and locally varying polynomial degrees, and the transmission
conditions of interface problems can be enforced weakly through
suitable penalty terms. In particular, $h$-version IPDG
methods have proved to be highly effective for elliptic interface
problems \cite{cai,cai17}, since the jumps of the primal variable and of the
conormal flux across element boundaries are treated in a consistent,
energy-stable fashion. 
At the same time, \emph{$hp$}-version finite element methods, which
combine local mesh refinement with local polynomial degree elevation,
achieve exponential convergence rates for solutions that are analytic
away from isolated singularities, provided that geometrically graded
meshes are used; see
\cite{babuska,cangiani2017hp,chen2023jcp,dong,houston-schwab-suli2002,karkulik,perugia,schwab98}.
For interface problems, whose solutions belong to   $H^{1+r}$
  with $r\in(0,1/2)$ and piecewise analytic away from the interface, this capability is particularly attractive.
 These two observations motivate the present work. %: the
% development and analysis of an $hp$-version IPDG method for the interface eigenvalue
% problem.  
To the best of the authors' knowledge, no
{$hp$-version} IPDG method for interface eigenvalue problems has
been theoretically analyzed in the literature so far; this paper is intended
to fill this gap.
% , which inherits the geometric flexibility of DG methods while
% delivering the high accuracy of $hp$-approximations.

In the $h$-context,  a priori
error analysis of $h$-version IPDG methods has been carried out for
 interface problems \cite{cai,cai17,ern1} and eigenvalue problem  \cite{Boffi2010AN,brenner1, SunZhou2016}. Relying on these foundational
$h$-version IPDG results for interface problems, together with the
basic results on $hp$-version DG methods on polygonal and polyhedral
meshes \cite{babuska,cangiani2017hp,perugia,karkulik,schwab98}, we prove the $hp$-version convergence for the source problem in the broken energy norm.
%  When the
% solution belongs to $H^{1+r}$ with $r>1/2$, we obtain $hp$-version
% error bounds on mild polygonal/polytopal meshes, which are optimal in
% $h$ on such meshes and optimal in $p$ on conforming simplicial meshes.
% For solutions of low regularity $H^{1+r}$ with $0<r<1/2$, we prove the
% $hp$-convergence of the method and derive an optimal $h$-version error
% estimate. 
This convergence, however, does not yet suffice for the
convergence of the eigenvalue approximation; an additional ingredient
is required, namely the {$hp$-version discrete compactness} of
the DG spaces,  as in \cite{han}. In this work, we %extend the $h$-version discrete
% compactness result of \cite{pietro} to the $hp$-setting 
 establish the Sobolev inequality for piecewise $H^1$ functions (see Lemma \ref{pl}), which leads to
an $hp$-version discrete compactness property for DG spaces, on the
basis of which we prove the $hp$-convergence of the numerical
eigenpairs.  

Numerical experiments are conducted on an L-shaped domain and a thick L-shaped domain under piecewise constant coefficients
 to verify the performance of the IPDG method. 
On one hand, for \(h\)-refinement on quadrilateral and hexahedral meshes, low-regularity modes exhibit low convergence rates due to corner singularities; furthermore, a higher coefficient contrast enhances the singularity, thereby further amplifying the errors and reducing the convergence rates. 
On the other hand, \(p\)-refinement on simplicial meshes achieves a superconvergent high-order algebraic rate even for the most singular modes and exhibits exponential convergence for analytic solutions.

The remainder of this paper is organized as follows. In
Section~2 we introduce the interface eigenvalue problem, its weak
formulation,  and the
$hp$-version IPDG discretization together with the energy norm.
Section~3 is devoted to the a priori analysis of the source problem,
including the
$hp$-version error estimates (Theorem \ref{t3.3}, Remark \ref{r3.4},
Corollary \ref{c3.9}), and the pointwise convergence of the discrete source operators
(Theorem \ref{t3.10}). In Section~3 we prove the $hp$-version discrete
compactness (Theorem \ref{thm:compactness}) and the eigenvalue convergence and error
estimates (Theorem \ref{t3.13}). 
Section~4 reports numerical experiments on the L-shaped domain and the thick L-shaped domain, where we compare the convergence behaviors for constant and piecewise constant coefficients.

\section{Preliminaries}
Consider the following model  eigenvalue problem
\begin{subequations}\label{bs}
\begin{align}
   -\divg (\alpha \nabla u)&= \lambda u\text{ in } \Omega	,\\
  u&=0\text{ on }\partial \Omega	.
\end{align}
\end{subequations}
where $\Omega	 \subset \mathbb R^d$ $(d=2,3)$ be a bounded polyhedral Lipschitz domain and $\alpha_0\le \alpha(x)\le\alpha_1$ for two positive constants $\alpha_0$ and $\alpha_1$.
Throughout this paper, we assume that $\alpha$ is a piecewise $W^{1,\infty}$-function in the sense that $\Omega	$ can be divided into disjoint polyhedral subdomains $\Omega_j$ $(j=1,2,\cdots,J)$, $\Omega=\cup_{j=1}^J\overline{\Omega_j}$  and
$\alpha\in \prod_{j=1}^JW^{1,\infty}(\Omega_j)$.

% We introduce the functional space
% $$V:=\{v\in H^2(\Omega	): v=0\text{ on }\partial\Omega	\}$$
The variational form of the model  eigenvalue problem is   to find $  u \in H^1_0(\Omega)$ such that
\begin{align}\label{2.10a}
    a(  u ,   v )&=\lambda (u , v  ),\quad\forall  v \in  H^1_0(\Omega).
\end{align}
where $$a(u,v):=\int_\Omega	\alpha \nabla u\nabla v dx.$$

% From Lemma 2.1 in \cite{yangjie} we know that $C^\infty(\overline\Omega	)\cap H^1_0(\Omega	)$ is dense in $V$ and 
% \begin{align}\label{2.11a}
%   a(  u ,   v )&=(D^2 u,D^2v),~\forall  u,v \in  V.%\int_\Omega	\sum_{i,j=1}^{2}
%   % \frac{\partial^2 u}{\partial x_i\partial x_j}
%   % \frac{\partial^2 v}{\partial x_i\partial x_j}\,\mathrm{\Omega}x,\quad\forall  v \in  V.
% \end{align}

% \begin{align}
%     (\sum _{i=1}^n (u,A^{-1}u_i)\lambda_i  u_i-A\Delta u,v)_H
%        &=(\sum _{i=1}^n(u,A^{-1}u_i) A\Deltau_i, v)- (  u,\DeltaA v)\nonumber\\
%         &=(\sum _{i=1}^n(u,A^{-1}u_i) u_i-u,\DeltaA v)\nonumber\\
%         &=\lim_{n\rightarrow \infty}(\sum _{i=1}^n (u,A^{-1}u_i)\lambda_i  u_i,v)_H,~\forall v\in H.
% \end{align}
% Then by Risez representation theorem, we have
% \begin{align*}
%     \|A\Delta u-\sum _{i=1}^n (u,A^{-1}u_i)\lambda_i u_i\|_H=\sup\limits_{v\in H,\|v\|_H=1}(A\Delta u-\sum _{i=1}^n (u,A^{-1}u_i) u_i, v )_H\rightarrow 0~as~n\rightarrow\infty.
% \end{align*}

Let \(H^s(\Omega)\) denote the usual Sobolev space  with integer \(s\ge 0\), equipped with  the inner product $(u,v)_{s,\Omega}$,  the norm \(\|u\|_{s,\Omega}\) and seminorm \(|u|_{s,\Omega}\). 
For \(s=0\), we have \(H^0(\Omega)=L^2(\Omega)\) with the inner product
\(
  (u,v):=(u,v)_{0,\Omega}
\). 
For non-integer \(s=m+\sigma\) with \(m\in\mathbb N\) and \(0<\sigma<1\), the space \(H^s(\Omega)\) is defined as
\[
H^s(\Omega)=\left\{u\in H^m(\Omega):\ |u|_{s,\Omega}<+\infty\right\},
\]
with the norm  $\|u\|_{s,\Omega}=\sqrt{\|u\|_{m,\Omega}^2+|u|_{s,\Omega}^2}$
% endowed with the inner product
% \(
% (u,v)_{s,\Omega}
% :=(u,v)_{m,\Omega}+[u,v]_{s,\Omega},
% \)
%  where
% \(
% (u,v)_{m,\Omega}\)
% % =\sum_{|\alpha|\le m}\int_{\Omega}\partial^\alpha u(x)\,\partial^\alpha v(x)\,dx
% is the standard inner product of \(H^m(\Omega)\) and
% \[
% [u,v]_{s,\Omega}
% :=\sum_{|\gamma|=m}\iint_{\Omega\times\Omega}
% \frac{\bigl(\partial^\gamma u(x)-\partial^\gamma u(y)\bigr)
% \bigl(\partial^\gamma v(x)-\partial^\gamma v(y)\bigr)}
% {|x-y|^{\,d+2\sigma}}\,dx\,dy .
% \]
% Accordingly, the norm is induced by the inner product
% \(
% \|u\|_{s,\Omega}
% =\sqrt{(u,u)_{s,\Omega}}\) %and the seminorm is defined as \(
% % |u|_{s,\Omega}
% % =\sqrt{[u,u]_{s,\Omega}}.
% \)
and the seminorm 
\[
|u|_{s,\Omega}^2
=\sum_{|\alpha|=m}\iint_{\Omega\times\Omega}
\frac{|\partial^\alpha u(x)-\partial^\alpha u(y)|^2}
{|x-y|^{\,d+2\sigma}}\,dx\,dy .
\]
% For integer $s=m\in\mathbb{N}$, the Gagliardo seminorm reduces to the standard Sobolev seminorm
% \[
% |u|_{m,\Omega}^2=\sum_{|\alpha|=m}\|\partial^\alpha u\|_{0,\Omega}^2,\qquad
% \|u\|_{m,\Omega}^2=\sum_{|\alpha|\le m}\|\partial^\alpha u\|_{0,\Omega}^2.
% \]
Let \(H_0^s(\Omega)\) denote the closure of \(C_0^\infty(\Omega)\) in \(H^s(\Omega)\).
It is known from \cite{grisvard} that \(H_0^s(\Omega)=H^s(\Omega)\)  and $H^{-s}(\Omega):=(H_0^s(\Omega))'=(H^s(\Omega))'$ for \(0<s<1/2\).
%  In particular, \(H^0(\Omega)=L^2(\Omega)\) is the space of square-integrable functions on \(\Omega\), with inner product
% $(\cdot,\cdot)$ and norm \(\|\cdot\|_{0,\Omega}\). 
For \(s\in [1,2)\) put
\(
H^{s}_{\Delta}(\Omega	):=\bigl\{\,u\in H^{s}(\Omega	):\ \Delta u\in L^{2}(\Omega	)\,\bigr\}
 %\text{ with the inner product } (u,v)_{H^{s}_{\Delta}(\Omega	)}:=(u,v)_{s,\Omega}+(\Delta u,\Delta v)  
\text{ with the norm }
\|u\|_{{s},\Delta,\Omega}^{2}:=\|u\|_{s,\Omega	}^{2}+\|\Delta u\|_{0,\Omega}^{2}.
\)

Define the broken Sobolev space for $s\ge 0$ as
\begin{align*}
  H^s(\mathcal T_h)
:=\biggl\{v\in L^2(\Omega)\,\bigg|\, v|_{K}\in H^s(K),\quad \forall K\in\mathcal T_h\biggr\}
\end{align*}
equipped with the norm
\(
  \|v\|_{H^s(\mathcal T_h)}:=\left(\sum_{K\in\mathcal T_h}\|v\|_{s,K}^2\right)^{1/2}.
\) 
Define \(\nabla_h\) and \(\Delta_h\) as the piecewise gradient and piecewise Laplace operator, respectively.
Throughout this paper, we use the notation $A \lesssim B$ (resp. $A \gtrsim B$) to indicate that $A \leq C B$ (resp. $A \geq C B$),  where $C$ is a positive constant independent of mesh sizes and polynomial degrees.

% We introduce  the {standard mollifier} $J_\tau\colon\mathbb R^d\to\mathbb R$ is defined by
%  \(
%  J_\tau(x):=\frac{1}{\tau^d}J\!\left(\frac{x}{\tau}\right) (\tau>0),
%  \)
%  where $$J(x)=
%  \begin{cases}
%  C_d\exp\left(-\dfrac{1}{1-|x|^2}\right), & |x|<1,\\[4pt]
%  0, & |x|\ge 1,
%  \end{cases}$$
%  It satisfies $J_\tau\in C^\infty_0(\mathbb R^d)$, $\operatorname{supp}J_\tau\subset \overline{B_\tau(0)}$, $J_\tau\ge 0$, and $\int_{\mathbb R^d}J_\tau(x)\,dx=1$. The convention $J_{\tau}*v$ is defined by
% \(J_{\tau}*v(x):=\int_{\mathbb R^d}J_\tau (x-y)v(y)dy\), where $v$ is defined on $\Omega$ and extended by zero to $\mathbb R^d$.
The following density result is  quoted from Lemma 3 in \cite{CD98}, where the proof follows
that of   Lemma 1.5.3.9 in \cite{grisvard}.
\begin{lemma}\label{lem2.1}
Let \(\Omega	\subset \mathbb R^{d}\) be a bounded polyhedral Lipschitz domain. Then for any \(s\in[1,2)\), \(C^{\infty}(\overline{\Omega	})\) is dense in
\(H^{s}_{\Delta}(\Omega	)\). %, that is, 
% \[
% \overline{\,C^{\infty}(\overline{\Omega	})\,}^{\ \|\cdot\|_{1+s,\Delta,\Omega	}}
% =H^{1+s}_{\Delta}(\Omega	).
% \]
\end{lemma}

\section{$hp$-version discontinuous Garlerkin discretization}
We consider shape-regular  meshes \(\mathcal T_h=\{K\}\) partitioning \(\Omega\) into  polyhedra in \(\mathbb R^d\), where the mesh is aligned with the subdomains \(\Omega_j\), meaning that each element \(K\in\mathcal T_h\) is contained in a single subdomain \(\Omega_j\).
 %In particular, all interfaces between different \(\Omega_j\) are resolved by the mesh and are unions of mesh faces.
 %Let $h=\max_{K\in\mathcal T_h}h_K$.
%parallelepipeds. %, with possible hanging nodes
\noindent
We introduce the standard DG space
\begin{align}
 V_{h  } &=\{v_{h  }\in L^2(\Omega	): v_{h  }|_ K \in P(K),~\forall  K\in\mathcal T_{h}\}%\text{or }\mathcal R_h\bigoplus \mathcal Q_h
\end{align}
where the polynomial space $P(K)\supset P_{p_K}(K)$  with $P_{p_K}(K)$ the   polynomial space of total degree  $p_K\ge 1$ on $K$. 
% Let $\mathcal{K}_h = \{ K \}$ be a shape-regular tetrahedral partition of $\Omega$. 
 For each element \(K\in\mathcal{T}_h\), denote \(h_K = \operatorname{diam}(K)\) as the diameter of $K$.
Let $\mathrm h( x): = \max\{h_K, h_{K'}\}$ (resp. $\mathrm{p}(x):=\min\{p_K, p_{K'}\}$), if $ x$ is in the
interior of $\partial K \cap \partial K'$ for two neighboring elements in the mesh $\mathcal{T}_h$, and $\mathrm h( x): = h_K$ (resp. $\mathrm p( x): = p_K$) if $ x$
is in the interior of $K$ or  in the interior of $\partial K \cap \partial\Omega$.
We will impose a  condition on the polynomial degree and mesh size distribution:
\[\frac{1}{C}h_K \le h_{K'} \le C h_K \text{ and }
\frac{1}{C}p_K \le p_{K'} \le C p_K,
\quad \forall K,K'\in\mathcal{T}_h\ \text{s.t.}\ K\cap K'\neq\emptyset.
\]
% similarly, we can define the polynomial degree function $\mathrm{p}(x)$ by $p_K$ and $p_{K'}$. 
Let $\mathcal E_I$ and $\mathcal{E}_\partial$ be respectively the set of  internal faces and the set 
of boundary faces of partition $\mathcal T_{h}$, 
$\mathcal{E}_h:=\mathcal E_I\cup\mathcal{E}_\partial$, $F \in \mathcal E_I$ be the interface of two adjacent
elements $ K^\pm$, and $ \bm \nu^\pm$ be the unit outward normal vector of the face $F$ associated with $ K^\pm$. 
%  {We use $h_F:=\max(h_{K^+},h_{K^-})$ to represent the maximum  diameter of the circumcircle sharing the face $F$, respectively}.
  {We denote by $\bm v^\pm = (\bm v|_{K^\pm} )|_F$, $ v^\pm = ( v|_{K^\pm} )|_F$ and introduce two notations:
% \begin{align*}
\(
% \llbracket  \bm v\rrbracket  &=  \bm v^+ \cdot  \bm\nu^+ +\bm   v^- \cdot  \bm\nu^-,~~
\llbracket v\rrbracket  =    v^+   \bm\nu^+ +    v^-   \bm\nu^-,~~
% \{ \bm v\} =
% ( \bm   v^+ + \bm    v^-)/2,~~
\{ \bm v\} =
( \bm  v^+ +  \bm  v^-)/2.\)
% \end{align*}
If $F \in \mathcal{E}_\partial$,  we define $\llbracket   v\rrbracket $ and $\{\bm v\}$ on $F$,
respectively, as  $
% \llbracket  v\rrbracket  =  v\cdot  \bm\nu,~~
\llbracket   v\rrbracket  =   v  \bm\nu,~~
% \{ v\} =
%   v,~~
\{\bm v\} =
\bm v.$
Let $u\in H^{1+s}(K)$ be as in \eqref{bs} for some $1/2>s>0$ and $v\in H^{1-s}(K)$;
then $\alpha\nabla u\in H^s(K)$ and $\nabla v\in H^{-s}(K):=(H^s_0(K))'$, and the following integration by parts formula holds (by Lemma \ref{lem2.1}): %(see (2.7) in \cite{cai}):
\begin{align}
  \int_K \alpha\nabla u\cdot\nabla v dx +\int_K \divg(\alpha\nabla u) v dx= \int_{\partial K} \alpha\nabla u\cdot\bm\nu v ds,
  \label{bs1}
\end{align}
where $\alpha\nabla u\cdot\bm\nu \in H^{s-1/2}(\partial K)$.
Integrating by parts on \eqref{bs}, we have
\begin{align}
  a_h(u,v)=\lambda( u, v ),~\forall v\in V_h,\label{10s}
 \end{align}
 where
 \begin{align}
  a_h(u,v):&= \int_{\Omega	} \alpha\nabla_h u \cdot \nabla_h  vdx - \int_{\mathcal E_h}( \{\alpha\nabla_h u\}\llbracket  v      \rrbracket+\{\alpha \nabla_h v\}\cdot\llbracket u      \rrbracket )ds\nonumber\\
  &~~~+\int_{\mathcal E_h}(\eta \mathrm h^{-1}\mathrm p^2 \llbracket  u      \rrbracket \cdot \llbracket  v\rrbracket) ds,\label{10}
 \end{align}
 and $\eta$ is a positive penalty parameter to be determined.
 Consider the following boundary   problem of finding $w\in H^1_0(\Omega)$ such that
% \begin{subequations}
\begin{align}\label{bv}
   -\divg (\alpha \nabla w)&= f\text{ in } \Omega.
  % w&=0\text{ on }\partial \Omega	.
\end{align}
% \end{subequations}
Similar as \eqref{10s}, the DG discretization of \eqref{bv} is to find $  w_{h  }\in V_{h  }$ such that
\begin{align}\label{2.10b}
    a_h(  w_{h  },   v_{h  })&=(  f,  v_{h  }),\quad\forall  v_{h  }\in  V_{h  }.
\end{align}
%The above two equalities give the following Galerkin orthogonality
%\begin{align}\label{2.11a}
%    a_h( w_{h  }- w,  v_{h  })&=0,\quad\forall v_{h  }\in \b V_{h  }.
%\end{align}
The following Galerkin orthogonality holds:
\begin{align}
 a_h(w-w_h,v)=0\quad \forall v\in V_h.\label{1001}
\end{align}
Define the following DG norms
\begin{align*}
    &\interleave v\interleave _h^2:=\| \nabla_h v\|_{0,\Omega	}^2+\| v\|_{0,\Omega	}^2+\|\mathrm h^{-1/2}\mathrm p\llbracket  v\rrbracket \|_{0,\mathcal E_h}^2,\\
  &\|v\|_h^2:=\interleave v\interleave _h^2+\|\mathrm h^{1/2}\mathrm p^{-1}\{\alpha\nabla_h  v\}\|_{0,\mathcal E_h}^2,\\
  &|v|_{h}^2:=\|v\|_h^2-\|  v\|_{0,\Omega}^2,
\end{align*}
where $\|\cdot\|_{0,\mathcal E_h}$ represents the $L^2$-norm on the face skeleton $\mathcal E_h$.

The next lemma  originates from the simplicial version of Lemma 2.1 in \cite{cai} with $\alpha=1$.
Checking its proof reveals that it still holds for general polygonal partitions in $\mathbb{R}^2$  and $\alpha\in \prod_{j=1}^JW^{1,\infty}(\Omega_j)$, since each edge of a polygon is an edge of its sub-triangle. 
\begin{lemma}
    % [Lemma 2.1 in \cite{cai}]
    \label{lem2.2} Let $K\in\mathcal T_h$ be a polygon in $\mathbb R^2$ or a tetrahedron in $\mathbb R^3$.
    Letting $F$ be a face ($d=3$) or an edge ($d=2$) of  $K$, and $0<\epsilon<1/2$, for any $\phi\in H^{1+\epsilon}(K)$ with $\Delta\phi\in L^2(K)$, there exists a positive constant $C$ independent of $\phi$ and $h_K$ such that
    \begin{equation}\label{eq:2.8}
    \|\alpha\nabla\phi\cdot\bm{\nu}\|_{\epsilon-1/2,F}
    \le C\Big(\|\nabla\phi\|_{\epsilon,K} + h_K^{1-\epsilon}\|\divg(\alpha\nabla\phi)\|_{0,K}\Big).
    \end{equation}
    \end{lemma}

    For each single polyhedral element $K\in\mathcal{T}_h$, there is a  simplex  ${\mathcal K}$ such that $K\subset{\mathcal K}$. %and $dist(\partial K,\partial \mathcal K)>0$. 
     We assign to    $\mathcal K$  the  mesh size $h_\mathcal K$ such that $h_ K\lesssim h_\mathcal K\lesssim h_K$.  Denote by $\widetilde{\mathcal T}_h$  the set of  all such uniformly shape-regular simplices and define ${\widetilde{\Omega}}:=\cup_{\mathcal K\in\widetilde{\mathcal T}_h} \overline{\mathcal K}$. Then 
${\widetilde{\Omega}}$ is  a polyhedral domain such that $\Omega\subset {\widetilde{\Omega}}$.

It is well known (see, e.g.,  \cite{adams2003}) that  there exists a linear extension operator $\mathfrak{E}\colon H^{s}(\Omega)\to H^{s}(\mathbb{R}^{d})$ for $s\ge 0$ satisfying $\mathfrak{E}v\big|_{\Omega}=v$ and
  \begin{align}\label{extension}
  \|\mathfrak{E}v\|_{s,\mathbb{R}^{d}}\leq C_{\mathfrak{E}}\|v\|_{{s},\Omega},
\end{align}
  where $C_{\mathfrak{E}}$ is a positive constant depending only on $s$ and $\Omega$.

The following lemma is a standard result on polynomial approximation in Sobolev spaces (see Lemma 4.5 in \cite{babuska}, Lemma 4.4 in \cite{houston-schwab-suli2002} and Proposition 4.9 in \cite{perugia}).
  \begin{lemma}\label{lem:frac_sob_interp}
    There are linear continuous operators $\Pi_p^{\mathcal  K}\colon H^s(\mathcal K)\to P_{p_{\mathcal K}}(\mathcal K)$ such that for $v\in H^s(\mathcal K)$
    \begin{equation}
    \|v-\Pi_p^{\mathcal K} v\|_{q,\mathcal K} \lesssim h_{\mathcal K}^{\min(p_{\mathcal K}+1,s)-q} p_\mathcal K^{q-s}\|v\|_{s,\mathcal K},\quad 0\le q\le s.
    \label{eq:2.12s}
    \end{equation}
    Moreover, if $v \in P_{p_\mathcal K}(\mathcal K)$ then $\Pi_p^{\mathcal K}v = v.$
\end{lemma}
  \begin{definition}[Definition 7 in \cite{cangiani2017hp}]
    For each element \(K\) in the computational mesh \(\mathcal{T}_h\), we define the family \(\mathcal{T}_b^K\) of all possible \(d\)-dimensional simplices contained in \(K\) 
    and having at least one $(d-1)$-face in common with \(K\). Moreover, we write \(K_b^F\) to denote a simplex belonging to \(\mathcal{T}_b^K\) which shares with \(K \in \mathcal{T}_h\) the specific $(d-1)$-face \(F \subset \partial K\).
    \end{definition}
    
    % \begin{definition}
    % An element \(K \in \mathcal{T}_h\) is said to be {p-coverable} with respect to \(p \in \mathbb{N}\), if there exists a set of \(m_K\) overlapping shape-regular simplices \(\widetilde{K}_i\), \(i = 1, \dots, m_K\), \(m_K \in \mathbb{N}\), such that
    % \begin{equation}
    % \text{dist}(K, \partial \widetilde{K}_i) < C_{as} \frac{\text{diam}(\widetilde{K}_i)}{p^2}, \qquad \text{and} \qquad |\widetilde{K}_i| \geq c_{as} |K| \tag{7}
    % \end{equation}
    % for all \(i = 1, \dots, m_K\), where \(C_{as}\) and \(c_{as}\) are positive constants, independent of \(K\) and \(\mathcal{T}_h\).
    % \end{definition}
   For  simplicity of discussion,  hereafter we assume that \(\mathcal{T}_h\) is a mildly polyhedral mesh in the sense that, for every \(K \in \mathcal{T}_h\), the ratio \(\frac{|K|}{\sup_{K_b^F \subset K} |K_b^F|}\) is bounded above by a positive constant independent of the mesh size \(h\).
   This assumption ensures that  the  measure  every element $K$ is uniformly bounded by a constant multiple (independent of $h$) of the measure of its largest interior face-supporting sub-simplex.
  
  To guarantee that the number of faces each element possesses
remains bounded under mesh refinement,
hereafter we also assume that there exists a positive constant $C$, independent of the mesh parameters, such that
   \begin{equation}\label{eq:2.14}  
    \max_{K \in \mathcal{T}_h} \mathrm{card}\{F \in \mathcal E_h : F \subset \partial K\} \leq C.
    \end{equation}
  %  \begin{lemma}
      Let \(K \in \mathcal{T}_h\) and \(F \subset \partial K\) denote one of its faces. Then, Lemma 11 in \cite{cangiani2017hp} showed that the following inverse inequality holds
      \begin{align}
      \|v\|_{0,F}^2 \leq C p_K^2 h_K^{-1} \|v\|_{0,K}^2,~ \forall v \in {P}(K).\label{8}
      % \|v\|_{1,F}^2 \leq C p_K^4 h_K^{-2} \|v\|_{0,F}^2,~ \forall v \in {P}_{p_K}(K).\label{9}
      \end{align}
      % \end{lemma}
    % Using \eqref{9}, .
    Using  \eqref{eq:2.14} and \eqref{8},  it is immediate that $\interleave\cdot\interleave_h$ and $\|\cdot\|_h$ are equivalent norms in $V_h$; 
    Lemma 27 in \cite{cangiani2017hp} showed that \(a_h\) is continuous on \(V_h\) with respect to the seminorm \(|\cdot|_h\), and that it is coercive on \(V_h\) for  large enough \(\eta\), i.e.,  there exist constants \(C_{\mathrm{cont}}>0\) and  \(C_{\mathrm{coer}}>0\) satisfying
\[
a_h(v_h,v_h) \ge C_{\mathrm{coer}} |v_h|_h^2,\qquad
|a_h(v_h,w_h)| \le C_{\mathrm{cont}} |v_h|_h |w_h|_h
\]
for all \(v_h,w_h\in V_h\).

The following Sobolev inequality, whose proof   is inspired by  Lemma 2.1 in \cite{arnold}, yields the  Poincar\'e  inequality and  ensures the coercivity of $a_h$ on $V_h$ with respect to the DG norms $\interleave\cdot\interleave_h$ and $\|\cdot\|_h$.   
The Poincar\'e inequality for simplical partition can also be found in  \cite{brenner2003}.   
\begin{lemma}[Sobolev inequality]\label{pl}For any $\varepsilon\in(0,1/2)$, 
  there is a constant $C$ independent of $h$ such that 
  \begin{align}\label{poin}
  \|v\|_{1/2-\varepsilon,\Omega}^2 \leq C\left(
  \|\nabla_h v\|_{0,\Omega}^2
  +\|\mathrm h^{-1/2}\llbracket  v\rrbracket \|_{0,\mathcal E_h}^2
  \right),~\forall v \in H^1(\mathcal T_h).
  \end{align}
  \end{lemma}  
  \begin{proof}
    Let \(q\in C^\infty(\overline{\Omega})\) and let \(\varepsilon\in(0,1/2)\) be sufficiently small, depending on the geometry of \(\Omega\).   Introduce the auxiliary problem of finding $\psi\in H^1(\Omega)$ such that 
  \begin{equation}
    -\Delta \psi = q ~ \text{in } \Omega,\text{ and }
    \psi  = 0 ~ \text{on } \partial\Omega.
    \end{equation}
    Then we deduce  
    \begin{align}\label{3.8}
      \| \psi\|_{3/2+\varepsilon,\Omega}\lesssim \|q\|_{\varepsilon-1/2,\Omega}.
    \end{align}
    Integration by parts on each element $K$ gives
  \begin{align}
      -\int_K v \Delta \psi \,\mathrm{d}x
      = \int_K \nabla v \cdot\nabla\psi \,\mathrm{d}x
      -\int_{\partial K} v \frac{\partial\psi}{\partial {\nu}} \,\mathrm{d}s.
  \end{align}
  By summing over all elements 
  \begin{align}\label{3.10}
 (v,q)
  &=   (\nabla_h v,\nabla\psi)
  -  \int_{\mathcal{E}_h}
  \llbracket v\rrbracket\cdot\nabla \psi  \mathrm{d}s\nonumber\\
   &\lesssim \|\nabla_h v\|_{0,\Omega}\|\nabla\psi\|_{0,\Omega}+\|\mathrm h ^{-1/2} \llbracket v\rrbracket\|_{0,\mathcal E_h} \|\mathrm h ^{1/2} \nabla \psi\|_{0,\mathcal E_h}.
  \end{align}
  By trace theorem and \eqref{eq:2.14} , we have
  \begin{align}
     \|\mathrm h ^{1/2} \nabla \psi\|_{0,\mathcal E_h}\lesssim \left(\sum_{K\in\mathcal T_h}\mathrm h ^{}(\mathrm h^{-1} \|\nabla \psi\|_{0,K}^2+\mathrm h^{2\varepsilon} |\nabla \psi|_{1/2+\varepsilon,K}^2)\right)^{1/2}.\label{3.11}
  \end{align}
  \eqref{3.10} together with  \eqref{3.11} and \eqref{3.8} yields %the bound of $\|v\|_{0,\Omega}$ in \eqref{poin}. % The argument similar as above for the bound of $\|\nabla_h v\|_{0,\Omega}$ is also valid.
  \begin{align}\label{poin1}
    |(v,q)|^2 \leq C\left(
    \|\nabla_h v\|_{0,\Omega}^2
    +\|\mathrm h^{-1/2}\llbracket  v\rrbracket \|_{0,\mathcal E_h}^2
    \right)\|q\|_{\varepsilon-1/2,\Omega}^2,~\forall q\in C^\infty(\overline\Omega).
    \end{align}
    Denote $
X:=H^{1/2-\varepsilon}(\Omega) $ and $\langle F_v,q\rangle_{X'', X'} := ( q, v),~\forall q\in C^\infty(\overline\Omega).$
   Since $C^\infty(\overline\Omega)$ is dense in $X'=H^{\varepsilon-1/2}(\Omega)$, \eqref{poin1} implies that $\langle F_v,q\rangle_{X'', X'}$ can be extended continuously to $q\in X'$ such that $F_v\in X''$ and  $\langle F_v,q\rangle_{X'', X'} := \lim\limits_{i\to\infty}( q_i, v), $ $q_i\to q \text{ in } X'$, $q_i\in C^\infty(\overline{\Omega})$.
    % Hence   we get %$v\in L^2(\Omega)$ and
    % \begin{align}\label{poin2}
    %   \|v\|_{0,\Omega}^2 \leq C\left(
    %   \|\nabla_h v\|_{0,\Omega}^2
    %   +\|\mathrm h^{-1/2}\llbracket  v\rrbracket \|_{0,\mathcal E_h}^2
    %   \right).
    %   \end{align}
    % Let $v\in C^\infty(\overline\Omega)$ in \eqref{poin1}; then 
    % \begin{align}\label{poin3}
    %   \|v\|_{1/2-\delta,\Omega}^2 \leq C\left(
    %   \|\nabla_h v\|_{0,\Omega}^2
    %   +\|\mathrm h^{-1/2}\llbracket  v\rrbracket \|_{0,\mathcal E_h}^2
    %   \right).
    %   \end{align}
      The Riesz map on \(X\) is defined by
\(
R_X:X\to X'\) such that
\(
\langle R_X w,z\rangle_{X',X}=(w,z)_X,~ \forall z\in X.
\)
It is an isometric isomorphism. We equip \(X'\) with the induced inner product
\(
(q,e)_{X'}:=(R_X^{-1}e,R_X^{-1}q)_X,~ \forall e,q\in X'.
\)
The Riesz map on \(X'\) is defined by
\(
R_{X'}:X'\to X''
\) such that 
\(\langle R_{X'}e,q\rangle_{X'',X'}=(e,q)_{X'},~\forall q\in X'.
\)
Let $\tilde{v}:=R_X^{-1}R_{X'}^{-1}F_v\in X$. We have for any $q\in X'$
\begin{align}
  \langle F_v,q\rangle_{X'', X'}
= \big(R_{X'}^{-1}F_v,\,q\big)_{X'} 
= \big(R_X^{-1}q,R_X^{-1}R_{X'}^{-1}F_v\big)_X 
= \big(R_X^{-1}q,\tilde v\big)_X
   = \langle q,\tilde v\rangle_{X',X}.
\end{align}
Taking $q\in C^\infty(\overline\Omega)$, then $( q,\tilde v-v)=0$; it implies that $ v=\tilde v\in X$ in $L^2(\Omega)$.  
Taking the supremum in \eqref{poin1} over  $q\in H^{\varepsilon-1/2}(\Omega)$ with $\|q\|_{\varepsilon-1/2,\Omega}=1$  yields the assertion \eqref{poin}.
%       Let $Q:=\{v\in L^2(\Omega):        \|\nabla_h v\|_{0,\Omega}^2
%         +\|\mathrm h^{-1/2}\llbracket  v\rrbracket \|_{0,\mathcal E_h}^2<\infty\}$.
%        Due to \eqref{poin2}, $Q$ is a Hilbert space with the inner product
%         \[
%         (v,w)_Q:=(\nabla_h v,\nabla_h w)+(\mathrm h^{-1/2}\llbracket  v\rrbracket ,\mathrm h^{-1/2}\llbracket  w\rrbracket )_{\mathcal E_h}.
%         \]
%     Next we show that  $C^\infty(\overline\Omega)$ is dense in $Q$; in fact, in virtue of $Q=\overline{C^\infty(\overline\Omega)}\bigoplus\overline{C^\infty(\overline\Omega)}^{\perp}$, it is sufficient
%   to show that $\overline{C^\infty(\overline\Omega)}^{\perp}=\{0\}$. Let $v\in \overline{C^\infty(\overline\Omega)}^{\perp}\subset Q$, then $(v,w)_Q=0$ for any $w\in C^\infty(\overline\Omega)$. 
%   It infers that $(v,w)=0$ for any $w\in H^1(\Omega)$.
% Let $K\in \mathcal T_h$; % such that at least one $(d-1)$-face of $K$ lies on $\partial\Omega$; 
% the space $\{w\in H^1(K): w=0\text{ and }\partial\Omega\cap \partial K\}$ can be extended to a subspace of $H^1_0(\Omega)$.
%  then $(v,w)_Q=\int_K \nabla v\cdot\nabla wdx=0$ for any $w\in  H^1(K)$ satisfying   $w=0$ on $\partial \Omega\cap\partial K$.
%     hence \eqref{poin2} and \eqref{poin3} hold for any $v\in H^1(\mathcal T_h)$.
\end{proof}
\begin{remark}
  For other  boundary conditions, including Neumann and Robin conditions, an assertion analogous to that of Lemma \ref{pl} still holds. 
  The proof is analogous, except  that the auxiliary problem should be modified accordingly. Hence, the numerical analysis in this paper can be extended to eigenvalue problems with  these boundary conditions.
\end{remark}

  The  coercivity of  $a_h$ in $V_h$  and the Sobolev inequality \eqref{poin} imply that the DG discretization \eqref{2.10b} is well-posed and the solution $w_h$ satisfies
  \begin{align}
    \|w_h\|_h\lesssim \|f\|_{0,\Omega}.\label{3.12}
  \end{align}
  % \begin{lemma}\label{lem:frac_sob_interp}
  %   For any function $v\in H^1(K)$ and any real number $r\in(0,1)$, there exists a positive constant $C$, which depends solely on the spatial dimension $d$, the shape regularity of $K$, and the exponent $r$, satisfying
  %   \[
  %   |v|_{r,K}\le C h_K^{-r}\|v\|_{L^2(K)}^{1-r}\|v\|_{H^1(K)}^{r}.
  %   \]
  %   The symbol $|v|_{r,K}$ stands for the fractional Sobolev semi-norm of $v$ on $K$.
  %   \end{lemma}
    
  % \begin{proof}
  %   We use the affine scaling transformation on the element. Let $F:\hat K\to K$ be the affine mapping, $h_K=\mathrm{diam}(K)$, and $\hat v(\hat x)=v(F(\hat x))$.
  %   For the reference element $\hat K$, there exists a constant $\hat C>0$ independent of the element such that the fractional-order Sobolev interpolation inequality holds:
  %   \[
  %   |\hat v|_{r,\hat K}\le \hat C \|\hat v\|_{0,\hat K}^{1-r}\|\hat v\|_{1,\hat K}^{r},\quad r\in(0,1).
  %   \]
  %   We perform the scaling estimates:
  %   \[
  %   |v|_{r,K}\lesssim h_K^{-r} |\hat v|_{r,\hat K},\quad
  %   \|v\|_{0,K}\lesssim h_K^{d/2}\|\hat v\|_{0,\hat K},\quad
  %   \|v\|_{1,K}\lesssim h_K^{d/2-1}\|\hat v\|_{1,\hat K}.
  %   \]
  %   Substitute the interpolation inequality:
  %   \[
  %   \begin{aligned}
  %   |v|_{r,K}
  %   &\lesssim h_K^{-r} \|\hat v\|_{0,\hat K}^{1-r}\|\hat v\|_{1,\hat K}^{r}\\
  %   &\lesssim h_K^{-r} \big(h_K^{-d/2}\|v\|_{0,K}\big)^{1-r}
  %   \big(h_K^{1-d/2}\|v\|_{1,K}\big)^{r}\\
  %   &= h_K^{-r} h_K^{-\frac d2(1-r)} h_K^{r(1-\frac d2)} \|v\|_{0,K}^{1-r}\|v\|_{1,K}^{r}\\
  %   &= h_K^{-r} \|v\|_{0,K}^{1-r}\|v\|_{1,K}^{r}.
  %   \end{aligned}
  %   \]This completes the proof.
  %   \end{proof}

  We adopt the following regularity assumption.

$\mathbf{R}(\Omega)$. For any $\xi \in L^2(\Omega)$, there exists $\varphi \in H^{1+r}(\Omega)$ for some $r\in(0,1]$ satisfying
\[
-\divg\Bigl(\alpha\nabla\varphi\Bigr)=\xi,\ \text{in }\Omega;\quad
\varphi=0\ \text{on }\partial \Omega,
\]
and
\begin{equation}\label{eq:3.21}
\|\varphi\|_{1+r,\Omega}\le C_r\|\xi\|_{0,\Omega},
\end{equation}
where $C_r$ denotes the prior constant dependent on $\alpha(x)$ and $\Omega$ but independent of the right-hand side $\xi$ of the equation.
The regularity assumption \(\mathbf{R}(\Omega)\) is known to hold for some \(r \in (0, 1/2)\) if \(\alpha\) is piecewise constant (see \cite{grisvard}  and Section 4 in \cite{costabel}), and for some \(r \in (1/2, 1]\) if \(\alpha \in W^{1,\infty}(\Omega)\) (see \cite{dauge}); and for some \(r \in (0, 1/2)\) 
if \(\alpha \in \prod_{j=1}^J W^{1,\infty}(\Omega_j)\) (see Theorem 3.1 in \cite{bonito}).

In the following theorem, we prove the error estimate of the discrete problem  (\ref{2.10b}) by establishing the  interpolation error estimates in DG-norm.
\begin{theorem}\label{t3.3}
% Assume that $\{\mathcal K_{h}\}$ is a family of  nonconforming  meshes. 
% Let $\alpha|_K\in W^{1,\infty}(K)$ for any $K\in \mathcal T_h$ and $\alpha|_K\ge \alpha_0>0$ and 
Let $\mathbf R(\Omega)$ be valid for some $r\in (0,1/2)$ and
%Let $w\in \b H^{3}(\Omega)$ and $\mathrm{curl}^3w\in \b H^{1/2+\delta}(\Omega)$ with $0<\delta$ then
%\begin{align}\label{2.22a}
%     \|w-w_{h  }\|_{h}&\lesssim h^{}\|w\|_{3,\Omega}+h^{3/2}\|\mathrm{curl}^3 w\|_{1/2+\delta,\Omega},~p=2,\\
%  \|w- w_{h  }\|_{h}&\lesssim \left(\sum_{K\in\mathcal T_{h}}(h_K^{\min(p+1,s)-2}p_K^{3.5-s}\|w\|_{s, K})^2\right)^{1/2},\quad p,s\ge3.\end{align}
let $w$ and $w_h$ be the solutions of \eqref{bv}  and \eqref{2.10b}, respectively. 
Then   
 \begin{align}
  \interleave w_h - w\interleave_h\lesssim p^{-2r}\bigl(h^{r} \|\nabla_h(v_h-w)\|_{H^r(\mathcal{T}_h)} + h \|\Delta_h( v_h-w)\|_{0,\Omega}\bigr)+
  \interleave v_h - w\interleave_h,~\forall v_h\in V_h.\label{c2}
 \end{align}  
 Let  $K\in \mathcal T_h$ be contained in the simplex  ${\mathcal K}:={\mathcal K}(K)\in\widetilde{\mathcal T}_h$
 such that if $\|w\|_{s_K, K}<\infty$ then $\|\mathfrak E w\|_{s_ K,\mathcal K}<\infty$ for every $ K\in \mathcal T_h$.
 Assume further that 
 $ w\in \Pi_{K\in\mathcal{T}_h} H^{s_K}(K)$ with $\min_{K\in\mathcal{T}_h}s_K>1.5$.  Then
% \begin{align}\label{c1}
%   \|w-w_{h  }\|_{h}\lesssim \inf_{ v_{h  }\in  { V}_h}\|w- v_{h  }\|_h
%    \end{align} 
%    and
  \begin{align}\label{2.22}
   %  \|w-w_{h  }\|_{h}&\lesssim h^{}\|w\|_{3,\Omega}+h^{3/2}\|\mathrm{curl}^3 w\|_{1/2+\delta,\Omega},~p=2,\\
  \|w- w_{h  }\|_{h}&\lesssim \left(\sum_{K\in\mathcal T_{h}}(h_K^{\min(p_K+1,s_K)-1}p_K^{1.5-s_K} \|\mathfrak E w\|^2_{s_K,\mathcal K}\right)^{1/2}. %,\quad p:={\min_{K\in\mathcal T_h}p_K}\ge 1.
  \end{align}
  % where   $A_K(w):=\|w\|_{s_K, K}$ and $\widetilde A_ K(w):=\|\mathfrak E w\|_{s_ K,\mathcal K}$ if $\|w\|_{s_K, K}<\infty$ for {the local regularity index} $s_K> 3.5$,
  % otherwise $A_K(w):=\|w\|_{s_K, K}+\|\alpha\Delta  w\|_{3/2+\delta, K}$ and $\widetilde A_K(w):=\|\mathfrak E w\|_{s_K,\mathcal K}+\|\alpha\Delta  w\|_{3/2+\delta, K}$  $(\delta>0)$ for $2\le s_K\le 3$.
%  where
%   \begin{align*}
%     A_K(w) :=\begin{cases}
%      \|w\|_{s_K, K},
%     & \text{if }  s_K\ge 2,\\[4pt]
%     \|w\|_{s_K, K}p_K^{\delta},~ \text{for any } \delta>0,
%     & \text{if } 1.5< s_K<2.
%     \end{cases}
%     \end{align*}    
\end{theorem}
\begin{proof} 

  Let \(v_h\) be arbitrary in \(V_h\).      By the coercivity of $a_h$ in $V_h$, we derive
  \begin{align}
    \interleave v_h - w_h \interleave_h^2
    &\lesssim  a_h(v_h - w_h, v_h - w_h) \nonumber \\
    &\lesssim a_h(v_h - w, v_h - w_h)\nonumber \\
    &\lesssim \interleave v_h - w \interleave_h \interleave v_h - w_h \interleave_h\nonumber \\
    &\quad + \int_{\mathcal E_h} \big(\{\alpha\nabla (v_h - w)\}\llbracket v_h - w_h \rrbracket + \{\alpha\nabla (v_h - w_h)\}\llbracket v_h - w \rrbracket\big)\mathrm{d}s \label{eq1}.
    \end{align}
For $d=3$, every face $F$ of $K\in \mathcal T_h$ can be divided into finite disjoint triangle $\{F_i\}_{i=1}^{N_F} $ with each $F_i$ is a face of a simplex $\mathcal K_i\subset K$, where $\max_{F\in \mathcal E_h}N_F\le N$ is uniformly bounded.
It is well known (see, e.g., \cite{schwab98}) that $\|v\|_{1,F_i}\lesssim p_K^2 h_K^{-1} \|v\|_{0,F_i},~ \forall v \in {P}(K)$.
By Sobolev interpolation theory and scaling argument, we have $\|v\|_{1/2-r,F_i}\lesssim p_K^{1-2r} h_K^{r-1/2} \|v\|_{0,F_i},~ \forall v \in {P}(K)$. Hence by Lemma \ref{lem2.2}
\begin{align}
&~~~\int_{F} \{\alpha\nabla (v_h - w)\}\llbracket v_h - w_h\rrbracket \mathrm{d}s= \sum_{i=1}^{N_F}\int_{F_i} \{\alpha\nabla (v_h - w)\}\llbracket v_h - w_h\rrbracket \mathrm{d}s\nonumber\\
&\lesssim\sum_{i=1}^{N_F}\int_{F_i} \|\{\alpha\nabla (v_h - w)\}\cdot \bm{\nu}\|_{r-\frac12,F_i} \bigl\|\llbracket v_h - w_h\rrbracket\bigr\|_{\frac12-r,F_i}\notag\\
&\lesssim \sum_{i=1}^{N_F}\left( \|\nabla (v_h - w)\|_{r,\mathcal K_i}+h^{1-r}\|\Delta (v_h - w)\|_{0,\mathcal K_i} \right)h^{r}\mathrm p^{-2r}\|\mathrm h^{-\frac12}\mathrm p\llbracket v_h - w_h\rrbracket\|_{0,F_i}\notag\\
&\lesssim \left( \|\nabla (v_h - w)\|_{r, K}+h^{1-r}\|\Delta (v_h - w)\|_{0,K} \right)h^{r}\mathrm p^{-2r}\|\mathrm h^{-\frac12}\mathrm p\llbracket v_h - w_h\rrbracket\|_{0,F}.
\end{align}
For $d=2$ and every edge $F$ of $K\in \mathcal T_h$, we immediately deduce from Lemma \ref{lem2.2}
\begin{align}
  &~~~\int_{F} \{\alpha\nabla (v_h - w)\}\llbracket v_h - w_h\rrbracket \mathrm{d}s
  \lesssim\int_{F} \|\{\alpha\nabla (v_h - w)\}\cdot \bm{\nu}\|_{r-\frac12,F} \bigl\|\llbracket v_h - w_h\rrbracket\bigr\|_{\frac12-r,F}\notag\\
  &\lesssim\left( \|\nabla (v_h - w)\|_{r,K}+h^{1-r}\|\Delta (v_h - w)\|_{0,K} \right)h^{r}\mathrm p^{-2r}\|\mathrm h^{-\frac12}\mathrm p\llbracket v_h - w_h\rrbracket\|_{0,F}.
  \end{align}
The combination of the above two estimates yields
    \begin{align}
        \int_{\mathcal E_h} \{\alpha\nabla (v_h - w)\}\llbracket v_h - w_h\rrbracket \mathrm{d}s
        % \lesssim \sum_{F\in\Gamma_h} \|\{\alpha\nabla (v_h - w)\}\cdot \bm{\nu}\|_{r-\frac12,F} \bigl\|\llbracket v_h - w_h\rrbracket\bigr\|_{\frac12-r,F}\nonumber\\
        % &\lesssim \sum_{F\in \mathcal{E}_h}\sum_{K,\partial K \supset F } \left( \|\nabla (v_h - w)\|_{r,K}+h^{1-r}\|\Delta (v_h - w)\|_{0,K} \right)h^{r}\mathrm p^{-2r}\|\mathrm h^{-\frac12}\mathrm p\llbracket v_h - w_h\rrbracket\|_{0,F}\nonumber\\
        \lesssim \mathrm p^{-2r}\bigl(h^{r} \|\nabla_h( w-v_h)\|_{H^r(\mathcal{T}_h)} + h \|\Delta_h( w-v_h)\|_{0,\Omega}\bigr) \interleave v_h - w_h\interleave_h.
        \label{eq:2-38}
        \end{align}
        It is obvious from the inverse equality \eqref{8} that
        \begin{align}
            \int_{\mathcal E_h} \{\alpha\nabla (v_h - w_h)\}\llbracket v_h - w\rrbracket \mathrm{d}s
           &\lesssim \|\mathrm h^{1/2}\mathrm{p}^{-1} \{\alpha\nabla (v_h - w_h)\}\|_{0,\mathcal E_h}\|\mathrm h^{-1/2}\mathrm{p}^{}\llbracket v_h - w\rrbracket \|_{0,\mathcal E_h}\nonumber\\
            &\lesssim\|\nabla_h(v_h-w_h)\|_{0,\Omega} \interleave v_h - w\interleave_h.
            \label{eq:2-39}
            \end{align}
The substitution of \eqref{eq:2-38} and \eqref{eq:2-39} into \eqref{eq1}  gives
\begin{align}
\interleave v_h - w_h\interleave_h\lesssim  p^{-2r}\bigl(h^{r} \|\nabla_h( w-v_h)\|_{H^r(\mathcal{T}_h)} + h \|\Delta_h( v_h-w)\|_{0,\Omega}\bigr)+
\interleave v_h - w\interleave_h.
\end{align}     
This together with the  triangle inequality $\interleave w_h - w\interleave_h\le \interleave v_h - w_h\interleave_h+\interleave w - v_h\interleave_h $   yields \eqref{c2}.

  {Let $\Pi_{h}$ be the global projection operator  which equals $\Pi_{p}^ K:=\Pi_p^\mathcal K$ on $ K$}. %where $\Pi_{p}^ K w:=(\Pi_{p}^\mathcal K w)|_K$
   First of all we shall prove
\begin{align}\label{2.22sa}
  \|w-\Pi_{h}w\|_{h}&\lesssim \left(\sum_{K\in\mathcal T_{h}}\left(h_K^{\min(p_K+1,s_K)-1}p_K^{1.5-s_K}\|\mathfrak E w\|_{s_K,\mathcal K}^2\right)\right)^{1/2},\quad s_K> 1.5,\\
  \interleave w-\Pi_{h}w\interleave_{h}&\lesssim \left(\sum_{K\in\mathcal T_{h}}\left(h_K^{\min(p_K+1,s_K)-1}p_K^{1.5-s_K}\|\mathfrak E w\|_{s_K,\mathcal K}^2\right)\right)^{1/2},\quad s_K>1,\label{2.22sb}
\end{align}
Let us denote $E_h(w)=w-\Pi_{h}w$ then
\begin{align*}
\|E_h(w)\|_{h}^2&= \left(\|\nabla_h E_h(w)\|_{0, \Omega}^2+\| E_h(w)\|_{0, \Omega}^2\right)
    + \|\mathrm h^{1/2}\mathrm p^{-1}\{\alpha\nabla E_h(w)\}\|_{0,\mathcal{E}_h}^2+\|\mathrm  h^{-1/2}\mathrm p E_h(w)\rrbracket \|_{0,\mathcal{E}_h}^2\\%+
    %h_f^{-3}\|\llbracket E_h(w)\rrbracket \|_{0,f}^2 \\
    &~~~:=I_1+I_2+I_3,
\end{align*}
and 
% \begin{align*}
  $\interleave E_h(w)\interleave_{h}^2=I_1+I_3.$ 
% \end{align*}
%For the estimate of $I_2$, it is obvious that
%\begin{align*}
%    \| E_h(w)\|_{0, K}\lesssim h_f^{\min(s_0,p_K)}p_K^{-(s_0-1)}\|w\|_{s_0, K}.
%\end{align*}
We first estimate $I_1$. Using the error estimate of $\Pi^ K_{p}$ in Lemma \ref{lem:frac_sob_interp}, we have
\begin{align*}
\| E_h(w)\|_{0, K}+\|\nabla E_h(w)\|_{0, K}\lesssim h_K^{\min(p_K+1,s_K)-1}\|\mathfrak E w\|_{s_K,\mathcal K}.
\end{align*}
Let $F= \overline{K}_1\cap \overline{K}_2$ and $K_i\subset \mathcal K_i\in \widetilde{\mathcal{T}}_h$ for $i=1,2$. 
Let $\delta>0$ be sufficiently small.
%while for $k=2$ using inverse estimate we have
%\begin{align*}
%|\mathrm{curl}^2\Pi_{h  }^{div}\mathrm{curl} w|_{1, K_1\cup K_2}
%\lesssim h_f^{-1}|\mathrm{curl}^2\Pi_{h  }^{div}\mathrm{curl} w|_{0, K_1\cup K_2}\lesssim h_f^{-1}|\mathrm{curl} w|_{2, K_1\cup K_2}
%\end{align*}
%where we have used
%\begin{align*}
%|\mathrm{curl}^2(\Pi_{h  }^{div}\mathrm{curl} w-\mathrm{curl} w)|_{0, K_1\cap K_2}
%\lesssim |\mathrm{curl} w|_{2, K_1\cap K_2}.
%\end{align*}
Then we  estimate $I_2$: 
 we have for $i=1,2$
% \begin{align}
% \|\alpha\nabla  E_h(w)|_{K_i}\|_{0,f}&\lesssim h_{K_i}^{-1/2}\|\alpha\nabla  E_h(w)\|_{0, K_i}+(\|\alpha\nabla  E_h(w)\|_{0, K_i}|\alpha\nabla  E_h(w)|_{1, K_i})^{1/2}\nonumber\\
% &\lesssim \left(h_{K_i}^{\min(p_{K_i}+1,s_{K_i})-1.5}p_{K_i}^{1-s_{K_i}}+h_{K_i}^{\min(p_{K_i}+1,s_{K_i})-1.5}p_{K_i}^{1.5-s_{K_i}}\right)\|w\|_{s_{K_i}, K_i}\nonumber\\
% &\lesssim h_{K_i}^{\min(p_{K_i}+1,s_{K_i})-1.5}p_{K_i}^{1.5-s_{K_i}}\|w\|_{s_{K_i}, K_i},~\text{with }s_{K_i}\ge 2,\label{2.22s}
% \end{align}
% or
\begin{align}
\|\alpha\nabla  E_h(w)|_{K_i}\|_{0,F}&\lesssim h_{K_i}^{-1/2}\|\alpha\nabla  E_h(w)\|_{0, K_i}+h_{K_i}^{\delta}|\alpha\nabla  E_h(w)|_{1/2+\delta, K_i}\nonumber\\
% &\lesssim h_{K_i}^{-1}(\|\Delta  E_h(w)\|_{0, K_i}^2+|\Delta  w|_{1, K_i}^2)+h_f^{2\delta}(|\Delta  w|_{1/2+\delta, K_i}^2+|\nabla\Delta  w|_{1/2+\delta, K_i}^2)\nonumber\\
% &\lesssim h_{K_i}^{-1}\|\mathfrak E w\|_{s_{K_i},\mathcal K_i}^2+\|\alpha\nabla  w\|_{3/2+\delta, K_i}^2)\\
&\lesssim h_{K_i}^{\min(p_{K_i}+1,s_{K_i})-1.5}\left(p_{K_i}^{1-s_{K_i}}+p_{K_i}^{1.5-s_{K_i}+\delta}\right)\|\mathfrak E w\|_{s_{K_i},\mathcal K_i},~\text{with }s_{K_i}>1.5.  \label{2.22ss}
\end{align}
Next we  estimate $I_3$: from Lemma A.3 in \cite{prudhomme}, we have for $i=1,2$
\begin{align}
\|  E_h(w)|_{K_i}\|_{0,F}&\lesssim h_{K_i}^{-1/2}\|E_h(w)\|_{0, K_i}+(\| E_h(w)\|_{0, K_i}| E_h(w)|_{1, K_i})^{1/2}\nonumber\\
&\lesssim \left(h_{K_i}^{\min(p_{K_i}+1,s_{K_i})-0.5}p_{K_i}^{-s_{K_i}}+h_{K_i}^{\min(p_{K_i}+1,s_{K_i})-0.5}p_{K_i}^{0.5-s_{K_i}}\right)\|\mathfrak E w\|_{s_{K_i},\mathcal K_i}\nonumber\\
&\lesssim h_{K_i}^{\min(p_{K_i}+1,s_{K_i})-0.5}p_{K_i}^{0.5-s_{K_i}}\|\mathfrak E w\|_{s_{K_i},\mathcal K_i},~\text{with }s_{K_i}\ge 1.\label{2.72ss}
\end{align}
Hence we have proved \eqref{2.22sa} and \eqref{2.22sb}.
Next we consider the case $w\in H^{s}(\mathcal T_h)$ with $s>3/2$.
Using the Garlerkin orthogonality (\ref{1001})   we have
\begin{eqnarray*}
 &&\|w_{h  }- v_{h  }\|_{h}^2\lesssim a_h(w_{h  }- v_{h  },w- v_{h  })\lesssim \|w_{h  }- v_{h  }\|_{h}\|w- v_{h  }\|_{h},\quad \forall v_{h  }\in  { V}_h.
\end{eqnarray*}
Then
\begin{eqnarray}\label{2.22a}
 \|w-w_{h  }\|_{h}\lesssim \inf_{ v_{h  }\in  { V}_h}\|w- v_{h  }\|_h.
\end{eqnarray}
This together with \eqref{2.22sa}  yields \eqref{2.22}.
\end{proof}
% \begin{remark}
%   The error bound \eqref{2.22} of $w_h$ is an improved version of  \cite[Theorem 29]{cangiani2017hp} for the $hp$-version DG method,  with the difference being that the error bound of the former does not involve the Sobolev extension operator from 
%   $\Omega$ to $\mathbb R^d$, whereas it appears in the latter.
% \end{remark}
\begin{remark}\label{r3.4}
   Polluted  by the term $I_3$ which is  estimated by \eqref{2.72ss}, the error estimate \eqref{2.22} is suboptimal in $p$.
  Assume $\{\mathcal{T}_h\}$ is a family of conforming simplical meshes.
% Theorem 4.8 in \cite{babuska}  and
 Corollary 3.5 in \cite{karkulik}  give the $hp$-version error estimate for the $C^0$-conforming simplical finite element method: There is a linear bounded operator $I_h: {H}^1(\Omega) \to {H}^1(\Omega)\cap V_h$ such that
\[
% \|I_h v - v\|_{s,K} \lesssim h^{\min(p+1,l)-s} p^{s-l}\|v\|_{l,\omega_K} ,\quad l \ge s\ge 0. 
|v- I_{h}v|_{l,K}
\leq
C\,
h_K^{\min\{\hat p_K+1,s\}-l}
p_K^{l-s}
\sum_{K'\subset\omega_K}
\|v\|_{s,\omega_{K'}} ,~0\le l\le \min(s,2)
\]
% $\omega_K$ denotes a patch of elements around $K$ and 
where
$\omega_K
:=
\bigcup_{
\overline{K'}\cap\overline K\neq\varnothing} K'$ and 
$\hat p_K
:=
\min_{K'\subset\omega_K} p_{K'}.$
In such a case, we can replace $\Pi_h$ by $I_h$ in \eqref{2.22sa} and obtain the  optimal $hp$-version error bound  $h^{\min(p+1,s)-1} p^{1-s}\|w\|_{s,\Omega} (s>3/2$) of $\|w_h-w\|_h$.
\end{remark}

\begin{corollary}\label{c3.9}
  Let $\mathbf R(\Omega)$ be valid for some $r\in(0,1/2)$.
  It holds the following $h$-version error estimate for the discrete problem  (\ref{2.10b})
  \begin{align}\label{c3}
    \interleave w_h - w\interleave_h\lesssim h^r\|w\|_{1+r,\Omega}+h \|\Delta_h w\|_{0,\Omega}.
  \end{align}
Further assume that  $\mathbf R(\Omega)$ is valid  for some $r\in(1/2,1]$ and  $\{\mathcal T_h\}$ is a family of conforming simplical meshes; then the following $hp$-version error estimate holds
  \begin{align}\label{c4}
    \| w_h - w\|_h\lesssim p^{-r}h^{r} \| w\|_{1+r,\Omega}.
  \end{align}
  \end{corollary}
  \begin{proof}Taking $v_h=\Pi_h w$ in \eqref{c2} with $\Pi_h$ being the global linear interpolation operator and using the interpolation error estimate \eqref{eq:2.12s} we have
    \eqref{c3}.
Using the same argument as in \eqref{2.22},    the $hp$-version error estimate \eqref{c4} follows from \eqref{2.22a} together with the error bound for \(I_h\) stated in Remark \ref{r3.4}.
  \end{proof}
% The bound \eqref{c4} is optimal in both $h$ and $p$ under low regularity of $w$.

\begin{theorem}\label{t3.10}
Under the condition of Theorem \ref{t3.3},  there holds the following convergence result
  \begin{align}
    \interleave w-w_h\interleave_{h}\to 0  \text{ as }(h,p^{-1})\to 0.
  \end{align}
  \end{theorem}
  
  \begin{proof}
      The conclusion follows from the density of $C^\infty(\overline{\Omega_j})$ in $H^{1+r}_\Delta(\Omega_j)$ together with Theorem \ref{t3.3}.
    Indeed, for any given $\varepsilon>0$, there exists $\widetilde w\in \prod_{j=1}^J C^\infty(\overline{\Omega_j})$ such that
    \begin{align*}
            C \left(\sum_{j=1}^{J} \|\nabla( w- \widetilde w)\|_{r,\Omega_j}^2 \right)^{1/2}+C\left( \sum_{j=1}^{J}\|\Delta(  \widetilde w-w)\|_{0,\Omega_j}^2\right)^{1/2}+C\interleave w-\widetilde w\interleave_{h}<\frac{\varepsilon}{2},
    \end{align*}
    where $C>0$ is the hidden constant in \eqref{c2}. By \eqref{c2},
    \begin{align*}
      \interleave w_h - w\interleave_h&\le C p^{-2r}\bigl(h^{r} \|\nabla_h( w-\Pi_h \widetilde w)\|_{H^r(\mathcal{T}_h)} + h \|\Delta_h( \Pi_h \widetilde w-w)\|_{0,\Omega}\bigr)+
   C\interleave \Pi_h \widetilde w - w\interleave_h.\\
    &< \frac{\varepsilon}{2} +C p^{-2r}\bigl(h^{r} \|\nabla_h(\widetilde w-\Pi_h \widetilde w)\|_{H^r(\mathcal{T}_h)} + h \|\Delta_h( \Pi_h \widetilde w-\widetilde w)\|_{0,\Omega}\bigr)+
    C\interleave \Pi_h \widetilde w -\widetilde w\interleave_h.
    \end{align*}
    Note that 
    \begin{align}
      & C p^{-2r}\bigl(h^{r} \|\nabla_h(\widetilde w-\Pi_h \widetilde w)\|_{H^r(\mathcal{T}_h)} + h \|\Delta_h( \Pi_h \widetilde w-\widetilde w)\|_{0,\Omega}\bigr)+
      C\interleave \Pi_h \widetilde w -\widetilde w\interleave_h \nonumber\\
      \le\ &\widetilde C p^{-2r}\Bigl[
      h^{r}\cdot h^{\min(p+1,3)-(r+1)} p^{(r+1)-3}\|\widetilde w\|_{H^3(\mathcal{T}_h)}
      + h\cdot h^{\min(p+1,3)-2} p^{2-3}\|\widetilde w\|_{H^3(\mathcal{T}_h)}
      \Bigr]\nonumber\\
      &+ h^{\min(p+1,3)-1} p^{1-3}\|\widetilde w\|_{{H^3(\mathcal{T}_h)}} \nonumber\\
      % =\ & C\, h^{\min(p+1,3)-1} \|\widetilde w\|_{3,\Omega}
      % \bigl( p^{-2r+r-2}+p^{-2r-1}+p^{-2}\bigr) \nonumber\\
      =\ &\widetilde C\, h^{\min(p+1,3)-1}\bigl( p^{-r-2}+p^{-2r-1}+p^{-2}\bigr) \|\widetilde w\|_{{H^3(\mathcal{T}_h)}},
  \end{align}  
%   Note that 
%   \begin{align}
%     & C p^{-2r}\bigl(h^{r} \|\nabla_h(\widetilde w-\Pi_h \widetilde w)\|_{H^r(\mathcal{T}_h)} + h \|\Delta_h( \Pi_h \widetilde w-\widetilde w)\|_{0,\Omega}\bigr)+
%     \interleave \Pi_h \widetilde w -\widetilde w\interleave_h \nonumber\\
%     \le\ &\widetilde C p^{-2r}\Bigl[
%     h^{r}\cdot h^{\min(p+1,3)-(r+1)} p^{(r+1)-3}\|\widetilde w\|_{3,\Omega}
%     + h\cdot h^{\min(p+1,3)-2} p^{2-3}\|\widetilde w\|_{3,\Omega}
%     \Bigr]\nonumber\\
%     &+ h^{\min(p+1,3)-1} p^{1-3}\|\widetilde w\|_{3,\Omega} \nonumber\\
%     % =\ & C\, h^{\min(p+1,3)-1} \|\widetilde w\|_{3,\Omega}
%     % \bigl( p^{-2r+r-2}+p^{-2r-1}+p^{-2}\bigr) \nonumber\\
%     =\ &\widetilde C\, h^{\min(p+1,3)-1}\bigl( p^{-r-2}+p^{-2r-1}+p^{-2}\bigr) \|\widetilde w\|_{3,\Omega},
% \end{align}  
where $\widetilde C>0$ is a constant independent of $h$ and $p$.
Then 
\begin{align*}
  \interleave w_h - w\interleave_h<\frac{\varepsilon}{2}+\frac{\varepsilon}{2}=\varepsilon,
\end{align*}   
  whenever $0<h\le h_0\le 1$ and $p\ge p_0\ge 1$. Here $h_0$ and $p_0^{-1}$ are chosen sufficiently small so that 
  $\widetilde C\, h^{\min(p+1,3)-1}\bigl( p^{-r-2}+p^{-2r-1}+p^{-2}\bigr) (\sum_{j=1}^J\|\widetilde w\|_{3,\Omega_j}^2)^2<\frac{\varepsilon}{2}$.
  \end{proof}

\begin{theorem}
  Let $w\in H^1_0(\Omega	)$ and $w_h\in V_h$ be the solution of \eqref{bv} and \eqref{2.10b}, respectively. 
Let  $\mathbf R(\Omega)$ be valid for some $0<r<1/2$; then
  \begin{align}
&      \|w_h-w\|_{0,\Omega}\lesssim h^{r}  \interleave w - w_h\interleave_h+h^{2r}\|w\|_{r+1,\Omega}+h^{1+r}\|\Delta_h w\|_{0,\Omega}.\label{3.16}
  % &  \|\nabla_h(w-w_h)\|\lesssim h^{r_1}\|w-w_h\|_h+h\interleave\Pi_hw-w\interleave_h+\|\nabla_h(\Pi_hw-w)\|.\label{3.17}
  \end{align}
Assume that $\mathbf R(\Omega)$ is valid for some $1/2<r\le 1$; then
  \begin{align}
    \|w_h-w\|_{0,\Omega}\lesssim h^{r}p^{0.5-r}\|w_h-w\|_h,\label{3.18}
  \end{align}
  and   if $\{\mathcal{T}_h\}$ is a family of conforming simplical meshes, then
  \begin{align}
    \|w_h-w\|_{0,\Omega}\lesssim h^{r}p^{-r}\|w_h-w\|_h.\label{3.18s}
  \end{align}
  \end{theorem}
\begin{proof}Introduce an auxiliary problem: for any $\xi\in L^2(\Omega)$, find $\widetilde w\in H^1_0(\Omega)$ such that
\begin{align}\label{22sa}
  a(\widetilde w,v)=(\xi,v),~\forall v\in H^1_0(\Omega).
\end{align}
Let $\Pi^S_h$ be the special $\Pi_h$ with $p_K=1$ for all $K\in \mathcal{T}_h$.
Then
\begin{align}
    (w - w_h, \xi) &= a_h(w - w_h,\widetilde  w) = a_h(w - w_h,\widetilde w -\Pi_h^S\widetilde w)\nonumber \\
    &\lesssim \interleave w - w_h \interleave_h \interleave \widetilde w - \Pi_h^S\widetilde w\interleave_h\nonumber \\
    &\quad + \int_{\mathcal E_h} \big(\{\alpha\nabla (w - w_h)\}\llbracket\widetilde w -\Pi_h^S\widetilde w \rrbracket + \{\alpha\nabla (\widetilde w -\Pi_h^S\widetilde w)\}\llbracket w - w_h \rrbracket\big)\mathrm{d}s. \label{2.22sa1}
\end{align} 
Let $r\in(0,1/2)$. By Lemma \ref{lem2.2}, Lemma \ref{lem:frac_sob_interp} and \eqref{extension}, arguing as in \eqref{eq:2-38} we deduce  
\begin{align}
  &~~~\int_{\mathcal E_h} \{\alpha\nabla (\widetilde w -\Pi_h^S\widetilde w)\}\llbracket w - w_h\rrbracket \mathrm{d}s\notag\\
  % \lesssim \sum_{F\in\mathcal E_h} \|\{\alpha\nabla(\widetilde w-\Pi_h^S\widetilde w)\}\cdot\bm{\nu}\|_{r-\frac12,F} \bigl\|\llbracket w - w_h\rrbracket\bigr\|_{\frac12-r,F}\nonumber\\
  % &\lesssim \sum_K \Bigl(\|\nabla (\widetilde w -\Pi_h^S\widetilde w)\|_{r,K} + h_K^{1-r}\bigl\|\Delta (\widetilde w - \Pi_h^S\widetilde w)\bigr\|_{0,K}\Bigr)h^{r}p^{-2r} \left(\Bigl\|h^{-\frac12}p\llbracket w - w_h\rrbracket\Bigr\|_{0,F}^2\right)^{\frac12}\nonumber\\
  &\lesssim \Bigl(h^{r}\|\nabla_h (\widetilde w -\Pi_h^S\widetilde w)\|_{H^r(\mathcal T_h)} + h\|\Delta_h(\widetilde w -\Pi_h^S\widetilde w)\|_{0,\Omega}\Bigr)
   p^{-2r}\interleave w - w_h\interleave_h\nonumber\\
  &\lesssim h^{r}p^{-2r} \|\xi\|_{0,\Omega} \interleave w - w_h\interleave_h.\label{2.23a}
\end{align}
Similarly, we have
\begin{align}
  &~~~\int_{\mathcal E} \{\alpha\nabla (w - w_h)\}\llbracket\widetilde w -\Pi_h^S\widetilde w\rrbracket \mathrm{d}s\nonumber\\
  &=\int_{\mathcal E} \{\alpha\nabla (w-\Pi^S_hw+\Pi^S_hw - w_h)\}\llbracket\widetilde w -\Pi_h^S\widetilde w\rrbracket \mathrm{d}s\nonumber\\
  &\lesssim \Bigl(h^{r}\|\nabla_h (w -\Pi_h^S w)\|_{H^r(\mathcal T_h)} + h\|\Delta_h(w - \Pi_h^S w)\|_{0,\Omega}\Bigr)
   p^{-2r}\interleave\widetilde w -\Pi_h^S\widetilde w\interleave_h\nonumber\\
   &~~~+ \|\nabla_h (\Pi_h^S w -w+w- w_h)\|_{0,\Omega}
   \interleave\widetilde w -\Pi_h^S\widetilde w\interleave_h\nonumber\\
   &\lesssim  (h^{r}\|w\|_{r+1,\Omega}+h\|\Delta_h w\|_{0,\Omega}+\|\nabla_h(w-w_h)\|_{0,\Omega})
   h^{r} \|\xi\|_{0,\Omega}.\label{2.22s}
\end{align}
The substitution of \eqref{2.22s} and \eqref{2.23a} into  \eqref{2.22sa1} gives \eqref{3.16}.
If  $\mathbf R(\Omega)$ is valid for some $1\ge r>1/2$. So  we take $\widetilde w^I:=\Pi_h\widetilde w$ to get from \eqref{2.22sa} and  $\|\widetilde w\|_{r+1,\Omega}\le C_r \|\xi\|_{0,\Omega}$ that
    \begin{align}
      |(w - w_h, \xi)|=|a_h(w-w_h,\widetilde{w}-\Pi_h\widetilde{w})|\lesssim \| w - w_h \|_h \| \widetilde w -\Pi_h \widetilde w\|_h\lesssim \| w - w_h \|_h h^rp^{0.5-r}\|\widetilde{w}\|_{1+r,\Omega}.
    \end{align}
   This gives \eqref{3.18}. \eqref{3.18s} can be proved similarly according to Remark \ref{r3.4}.
\end{proof}

The $h$-version  discrete compactness property for DG
approximations  was established in \cite[Lemma 8]{buffa} and \cite[Theorem 6.2]{pietro}. 
%  as part of a set of
% discrete functional analysis tools for DG methods.
% The $h$-version discrete compactness property of $V_h$  can be  found in \cite[Theorem 6.2]{pietro}.
 Next we immediately obtain the  $hp$-version discrete compactness property of $V_h$ from Lemma \ref{pl}. 
Let \(\mathcal{H}\) be a sequence of parameters \(\delta=\delta(h,p):=\sqrt{h^2+p^{-2}}\), where \(h\) denotes the mesh size and \(p\) the polynomial degree, such that \((h,p^{-1})\to 0\).
In what follows, \(V_h\)   are understood as \(V_h(p)\), meaning that \(V_h\)   depend on the polynomial degree \(p\).
\begin{theorem}[$hp$-version discrete compactness]\label{thm:compactness}
  Let \(\bigl\{v^{\delta}\bigr\}_{\delta\in\mathcal H}\) be a sequence bounded in the
\(\interleave\cdot\interleave_{h}\)-norm, where \(v^{\delta}\in V_h\),
\(\delta=\sqrt{h^{2}+p^{-2}}\), and \(p\) denotes the polynomial degree of \(V_h\). Then the sequence  $
   \bigl\{v^\delta\bigr\}_{\delta\in\mathcal{H}}$ is relatively compact in $L^2(\Omega)$.
  \end{theorem}
  \begin{proof} Let $  \|v^\delta\|_h\le M$ for all $\delta\in\mathcal{H}$  where $M$ is  a positive constant.
According to \eqref{poin}, for fixed $\varepsilon\in (0,1/2)$ we have $\|v^\delta\|_{1/2-\varepsilon,\Omega}\lesssim \interleave v^\delta\interleave_h\le M$ for all $\delta\in\mathcal{H}$.  
%  We extend $v^\delta$ for all $h\in\mathcal{H}$  by zero outside $\Omega$. By (5.13) in \cite{eymard}  and   Lemma 6.2 in \cite{pietro},
%  for any $0\ne\bm\xi\in\mathbb R^d$
%  \begin{align}
%   d\|{v^\delta(\cdot+\bm\xi)-v^\delta}\|_{L^1(\mathbb R^d)}/|\bm\xi|_{\ell^2} \le \sum_{K\in\mathcal T_h} \int_K |\nabla v^\delta|_{\ell^1} \mathrm{d}x
%   + \sum_{F\in\mathcal{E}_h}  \int_F \bigl\lVert\!\bigl[\![v^\delta]\!]\bigr\rVert \mathrm{d}s.
%  \end{align}
% The right-side hand term can be bounded by
%  \begin{align}
%    \|\nabla_h v^\delta\|_{0,\Omega} \left(\sum_{K\in \mathcal T_h}|K|\right)^{1/2}+
%   \sum_{F\in\mathcal{E}_h}  \left(\int_F \mathrm h^{-1}\mathrm p^{2}\bigl\lVert\!\bigl[\![v^\delta]\!]\bigr\rVert^2\mathrm{d}s\right)^{1/2}
%   \left(\sum_{F\in\mathcal{E}_h}\int_F\mathrm h \mathrm p^{-2}\mathrm{d}s\right)^{1/2}.
%  \end{align}
%  Hence 
%  \begin{align}
%   \|{v^\delta(\cdot+\bm\xi)-v^\delta}\|_{L^1(\mathbb R^d)}\lesssim M|\bm\xi|_{\ell^2}.
%  \end{align}
 Owing to the compact imbedding of $H^{1/2-\varepsilon}(\Omega)$ to $L^2(\Omega)$, the sequence $\bigl\{v^\delta\bigr\}_{\delta\in\mathcal{H}}$ is relatively compact in  \(L^2(\Omega)\).
%   Hence, $\{v^\delta\}_{\delta\in \mathcal H}$ is a Cauchy sequence in $L^2(\Omega)$ since, for all $\delta,\delta'\in\mathcal H$, using \eqref{eq:main}   yields
%  \[
%  \|v^\delta - v^{\delta'}\|_{L^2(\Omega)} \le \|v^{\delta}-v^{\delta'}\|_{L^1(\Omega)}^\theta \|v^\delta - v^{\delta'}\|_{L^6(\Omega)}^{1-\theta} \lesssim \|v^\delta - v^{\delta'}\|_{L^1(\Omega)}^\theta M^{1-\theta},
%  \]
%  where we have used the Sobolev interpolation inequality between $L^1(\Omega)$ and $L^6(\Omega)$ with  $\theta = \dfrac{6-2}{2(6-1)} \in (0,1)$.
 \end{proof}

Define the solution operators \(T:L^2(\Omega)\to H^1_0(\Omega)\) and \(T_h:L^2(\Omega)\to V_h\) by
$Tf:=w$ in \eqref{bv} and
$T_hf:=w_h$ in \eqref{2.10b}. Then \(T\) and \(T_h\) are compact and self-adjoint operators in \(L^2(\Omega)\).
In what follows, \(V_h\) and \(T_h\) are understood as \(V_h(p)\) and \(T_h(p)\), respectively, meaning that \(V_h\) and \(T_h\) depends on the polynomial degree \(p\).
\begin{theorem}
  There holds the uniform convergence
  \begin{align}\label{uni}
  \|T_h - T\|_{L^2(\Omega)} \to 0~\text{as } (h,p^{-1})\to \bm 0.
  \end{align}
  \end{theorem}
  
  \begin{proof}Let \(\delta=\sqrt{h^{2}+p^{-2}}\) and let \(p\) be the polynomial degree of \(V_h\).
    % Here we write \(V_h=V_h(p)\), meaning that \(V_h\) depends on the polynomial degree \(p\).
  % Since $\cup_{\delta\in\mathcal H}V_h$ is dense in $H_0^1(\Omega)$, 
  We deduce from Theorem \ref{t3.10} that $T_h$ converges to $T$ pointwisely in $L^2(\Omega)$ as $(h,p^{-1})\to 0$. 
  Thanks to the discrete compactness of $V_h$ in Theorem \ref{thm:compactness}, $\cup_{\delta\in\mathcal H}T_hBa$ is a relatively compact set in $L^2(\Omega)$ where $Ba$ is the unit ball in $L^2(\Omega)$. 
  In fact, Let us choose any sequence $\{v^\delta\}_{\delta\in\mathcal H}\subset Ba$.
   Note that $T$ is compact from $L^2(\Omega)$ to $L^2(\Omega)$ then $\{Tv^\delta\}_{\delta\in\mathcal H}$ is
    a relatively compact set in $L^2(\Omega)$. Hence it holds the collectively compact convergence $T_h \to T$ in $L^2(\Omega)$ as $(h,p^{-1})\to\bm 0$. Noting $T,T_h:L^2(\Omega)\to L^2(\Omega)$ are self-adjoint, 
   due to Proposition 3.7 or Table 3.1 in \cite{chatelin} the assertion is valid.
  \end{proof}

\begin{theorem}\label{t3.13}
  Let $\lambda$ and  $\lambda_{h}$ be the $k$-th $(k\ge1)$ eigenvalues of $T$ and $T_h$, respectively.
  Let Assumption $\mathbf R(\Omega)$ be valid for  some $r\in (0,1/2)$. Then  $\lambda_h$ will converge to $\lambda$ as $(h,p^{-1})\to \bm 0$; for any  eigenfunction $u_h$ of $T_h$ corresponding to $\lambda_h$ with $\|u_h\|_{0,\Omega}=1$ there exists an eigenfunction $u$ of $T$ corresponding to $\lambda$ such that
  \begin{align}\label{2.22111}
    |\lambda- \lambda_{h  }|^{1/2}+\interleave u-u_h\interleave_h&\lesssim h^{r};
    \end{align}
  %   , if $\{\mathcal{T}_h\}$ is a family of conforming simplical meshes then
  %   \begin{equation}\label{2.2211s} 
  %        \begin{align}
  %   % \interleave u-u_h\interleave_h&\lesssim p^{-r}h^{r},\\
  % |\lambda- \lambda_{h  }|^{1/2}&\lesssim h^{r};
  %   \end{align}
  % \end{equation}
  letting $\ker(T-\lambda^{-1})\subset H^{s}(\Omega)$ with $s>3/2$, it holds 
  \begin{align}\label{2.2211}
    |\lambda- \lambda_{h  }|^{1/2}+\interleave u-u_h\interleave_h&\lesssim h^{\min(p+1,s)-1}p^{1.5-s}, % \quad \text{with } p:={\min_{K\in\mathcal T_h}p_K},
    \end{align}
    and, if $\{\mathcal{T}_h\}$ is a family of conforming simplical meshes then 
   \begin{align}\label{2.221}
    |\lambda- \lambda_{h  }|^{1/2}+\interleave u-u_h\interleave_h&\lesssim h^{\min(p+1,s)-1}p^{1-s} .
    \end{align}
 \end{theorem}
 \begin{proof} The $hp$-convergence of $\lambda_h$ to $\lambda$ follows from the uniform convergence \eqref{uni} of $T_h$ to $T$ in $L^2(\Omega)$ and the spectral approximation theory \cite{BabuskaOsborn1991,chatelin}.
  Let \(\gamma\) be the algebraic multiplicity of the eigenvalue \(\lambda\) of \(T\) and  $u_j$ ($j=1,\ldots,\gamma$) be the associated orthonormal eigenfunctions. From Theorem 7.2 (inequality (7.12)), Theorem 7.3, and Theorem 7.4 in \cite{BabuskaOsborn1991}, we obtain
\begin{align}\label{3.s}
 |\lambda - \lambda_h| &\lesssim \sum_{i,j=1}^{\gamma} |((T - T_h)u_i, u_j)| + \left\|(T - T_h)|_{\ker(T-\lambda^{-1})}\right\|^2_{L^2(\Omega)},  \\
\|u_h - u\|_{0,\Omega}&\lesssim \left\|(T - T_h)|_{\ker(T-\lambda^{-1})}\right\|_{L^2(\Omega)} .\label{s1}
\end{align}
  By triangle inequality and the boundedness  \eqref{3.12} of $T_h$, we have
 \begin{align}
  \interleave u-u_h\interleave_h
  &\le \interleave \lambda Tu-\lambda_hT_hu_h\interleave_h \nonumber\\
  &\le \interleave \lambda Tu-\lambda T_h u\interleave_h
     +\interleave \lambda T_h u-\lambda_h T_h u\interleave_h
     +\interleave \lambda_h T_h u-\lambda_h T_h u_h\interleave_h \nonumber\\
  &\lesssim |\lambda|\,\interleave (T-T_h)u\interleave_h
     +|\lambda-\lambda_h|\,\| u\|_{0,\Omega}
     +|\lambda_h|\,\| u-u_h\|_{0,\Omega}.\label{s2}
\end{align}
This together with \eqref{s1}, \eqref{c3} and \eqref{3.16} yields the bound of $\interleave u-u_h\interleave_h$ in \eqref{2.22111}. 
      Let $\Pi^S_h$ be the special $\Pi_h$ with $p_K=1$ for all $K\in \mathcal{T}_h$. By the definition of  $T$, we have
   \begin{align}
   &~~~|( (T_h-T)u_i,u_j)|  =| a_h( (T_h-T)u_i,T u_j - \Pi_h^S T u_j) |\nonumber \\
   &\lesssim \interleave (T_h-T)u_i \interleave_h \interleave T u_j - \Pi_h^S T u_j \interleave_h\nonumber \\
   &\quad + \int_{\mathcal E_h} \{\alpha\nabla (T_h-T)u_i \}\llbracket T u_j - \Pi_h^S T u_j \rrbracket + \{\alpha\nabla  (T u_j - \Pi_h^S T u_j )\}\llbracket  (T_h-T)u_i \rrbracket \mathrm{d}s \label{eq11}
   \end{align}
   For any $v_h\in V_h$, we have
   \begin{align}
       &\int_{\mathcal E_h} \{\alpha\nabla (T_h u_i-v_h)\}\llbracket T u_j - \Pi_h^S T u_j\rrbracket \mathrm{d}s
       \lesssim  \|\mathrm h^{1/2}\mathrm p^{-1}\{\alpha\nabla (v_h  - T_hu_i)\}\|_{0,\mathcal E_h} \bigl\|\mathrm h^{-1/2}\mathrm p\llbracket T u_j - \Pi_h^S T u_j\rrbracket\bigr\|_{0,\mathcal E_h}\nonumber\\
       &\lesssim \|\nabla_h (v_h  - T_hu_i)\|_{0,\Omega} \interleave T u_j - \Pi_h^S T u_j\interleave_h\nonumber\\
       &\lesssim \|\nabla_h (v_h -T u_i+T u_i - T_hu_i)\|_{0,\Omega} \interleave T u_j - \Pi_h^S T u_j\interleave_h,
       \label{eq:2-3811}
       \end{align}
       and, arguing as in \eqref{eq:2-38},
   \begin{align}
       &~~~\int_{\mathcal E_h} \{\alpha\nabla (v_h  - Tu_i)\}\llbracket T u_j - \Pi_h^S T u_j\rrbracket \mathrm{d}s\notag\\
      %  \lesssim \sum_{F\in\mathcal E_h} \|\{\alpha\nabla (v_h  - Tu_i)\}\cdot \bm{\nu}\|_{r-\frac12,F} \bigl\|\llbracket T u_j - \Pi_h^S T u_j\rrbracket\bigr\|_{\frac12-r,F}\nonumber\\
       &\lesssim \sum_{F\in \mathcal{E}_h}\sum_{K,\partial K \supset F } \left( \|\nabla (v_h  - Tu_i)\|_{r,K}+\mathrm h^{1-r}\|\Delta (v_h  - Tu_i)\|_{0,K} \right)\mathrm h^{r}\mathrm p^{-2r}\|\mathrm h^{-\frac12}\mathrm p\llbracket \Pi_h^S T u_j\rrbracket\|_{0,F}\nonumber\\
       &\lesssim  p^{-2r}\bigl(h^{r} \|\nabla_h (v_h  - Tu_i)\|_{H^r(\mathcal{T}_h)} + h \|\Delta_h (v_h  - Tu_i)\|_{0,\Omega}\bigr) \interleave T u_j - \Pi_h^S T u_j\interleave_h.
       % &\lesssim \mathrm p^{-2r}\bigl(h^{r} \|\nabla_h (v_h  - Tu_i)\|_{H^r(\mathcal{T}_h)} + h \|\Delta_h Tu_i\|_{0,\Omega}+ h^{1+r-1}p^{2-2r} \|\nabla_h v_h\|_{r,\Omega}\bigr) \interleave T u_j - \Pi_h^S T u_j\interleave_h.
       \label{eq:2-381}
       \end{align}
 Taking $v_h=\Pi^S_hTu_i$ in \eqref{eq:2-3811}, \eqref{eq:2-381} and \eqref{c3}, we have
      \begin{align}
          &\int_{\mathcal E_h} \{\alpha\nabla (T_h-T)u_i\}\llbracket T u_j - \Pi_h^STu_j\rrbracket \mathrm{d}s\lesssim  h^{r}  \interleave T u_j - \Pi_h^STu_j\interleave_h.
          \label{eq:2-3911}
          \end{align}
      Similar as  \eqref{eq:2-381}, we have
      \begin{align}
          &\int_{\mathcal E_h} \{\alpha\nabla (T u_j - \Pi_h^STu_j)\}\llbracket (T_h  - T)u_j\rrbracket \mathrm{d}s\nonumber\\
         &~~~\lesssim  p^{-2r}\bigl(h^{r} \|\nabla_h(\Pi_h^ST  - T)u_j\|_{H^r(\mathcal{T}_h)} + h \|\Delta_h(\Pi_h^ST  - T)u_j\|_{0,\Omega}\bigr) \interleave T u_j - T_hu_j\interleave_h\nonumber\\
         &~~~\lesssim  h^{r}  \interleave T u_j - T_hu_j\interleave_h.
          \label{eq:2-391}
          \end{align}
The substitution of \eqref{eq:2-3911} and \eqref{eq:2-391} into \eqref{eq11} gives the bound of $|\lambda_h-\lambda|$ in \eqref{2.22111}.
% \eqref{2.2211s} is a direct consequence of \eqref{2.22111}, \eqref{s2}, \eqref{s1} and \eqref{c4}.
          By the Garlerkin orthogonality \eqref{1001} of $a_h$, we have
  \begin{align}
    |( (T_h-T)u_i,u_j)|  &=| a_h( (T_h-T)u_i,T u_j - v_h) |,~\forall v_h\in V_h\nonumber.
  \end{align}
Then, in  \eqref{2.2211} and \eqref{2.221}, the error bounds  for $|\lambda-\lambda_h|$  follow from the error bound \eqref{2.22} of $T_h$ and Remark \ref{r3.4}, 
 while those for  $\interleave u-u_h\interleave_h$ follow from these together with  \eqref{s2} and \eqref{s1}.
\end{proof}

\section{Numerical experiments}
We consider an L-shaped domain $\Omega^L = (-1,1)^2 \setminus [-1,0]^2$ constructed by gluing three rectangular subdomains together, with its reentrant vertex located at the origin and interior opening angle $\omega = 3\pi/2$.
The subdomains are defined by
\begin{subequations}\label{setting}
\begin{align}
  \Omega_1&:=\{(x_1,x_2)\in\Omega^L: x_1>0,\ x_2>0\}~\text{with } \alpha = \alpha_1>0,\\
  \Omega_2&:=\{(x_1,x_2)\in\Omega^L: x_1>0,\ x_2<0\}~ \text{with }\alpha = \alpha_2>0,\\
  \Omega_3&:=\{(x_1,x_2)\in\Omega^L: x_1<0,\ x_2>0\}~\text{with } \alpha = \alpha_3>0.
\end{align}
\end{subequations}
The smallest singular exponent $\beta>0$ for the corner singularity satisfies the transcendental equation
\[
\tan\frac{\beta\pi}{2}
=\frac{\sqrt{\alpha_1 \alpha_3 + \alpha_1 \alpha_2 + \alpha_2 a\alpha_3}}{\alpha_1}.
\]
The solution of \eqref{bv} satisfies \(w\in H^{1+\beta-\varepsilon}(\Omega),~ \forall \varepsilon>0.\) 
% When $\alpha_1=\alpha_2=\alpha_3$, we recover the well-known exponent $\beta = 2/3$.  
% Table 1 summarizes the leading singularity exponents \(\beta\) at the re-entrant corner for various coefficient combinations. 
For the coefficient combinations \((\alpha_1, \alpha_2, \alpha_3) = (1,1,1), (3,1,1), (6,1,1)\), and \((8,1,1)\), 
the corresponding singularity exponents \(\beta\) are \(0.6667, 0.4601,\) \( 0.3446\), and \(0.3025\), respectively. 
It is observed that as the coefficient contrast increases, \(\beta\) decreases significantly, 
indicating stronger singularities.
% The first five eigenvalues are $\lambda_1 \approx 9.639724,\ \lambda_2 \approx 15.197252,\ \lambda_3 \approx 19.739209\ (2\pi^2),\ \lambda_4 \approx 29.521481,\ \lambda_5 \approx 31.912640$.

Another computed domain  is the  3D thick L-shaped domain $\Omega^{tL} = \Omega^L \times (0,1)$, which uses the same settings as in \eqref{setting} and therefore shares the same singularity exponent.
When $a_1=a_2=a_3=1$, 
the eigenvalues admit the separable form
\(
\lambda = \lambda^{(2D)} + k^2\pi^2,~ k = 1,2,3,\dots,
\)
where $\lambda^{(2D)}$ denote the eigenvalues of $\Omega^L$.

For \(h\)-refinement on the  L-shaped domain \(\Omega^L\), we employ quadrilateral meshes (perturbed rectangular meshes). 
For \(h\)-refinement on the thick L-shaped domain \(\Omega^{tL}\), hexahedral meshes (perturbed cubic meshes) are utilized. 
For \(p\)-refinement, we adopt simplicial meshes to take advantage of the Bernstein-B\'ezier basis functions (see \cite{ainsworth2011}); specifically, \(\Omega^L\) is divided into 6 triangles, and \(\Omega^{tL}\) is partitioned into 18 tetrahedra. 
It is worth noting that the construction of Bernstein-Bézier basis functions on general polygonal meshes requires special treatment (see \cite{hackemack} for relevant 2D work).
In all numerical experiments, we set the penalty parameter to 
\(\eta = 10\). 
In what follows, the \(i\)-th eigenvalues computed by \(h\)-refinement and \(p\)-refinement are denoted by \(\lambda_{i,h}\) and \(\lambda_{i,p}\), respectively;
the associated convergence rates for \(h\)-refinement  are denoted as $r_{i,h}$. 
% \(
% \lambda_1 \approx 9.639724 + \pi^2 \approx \boldsymbol{19.509328},~
% \lambda_2 \approx 15.197252 + \pi^2 \approx \boldsymbol{25.066856},~
% \lambda_3 = 2\pi^2 + \pi^2 = \boldsymbol{3\pi^2} \approx 29.608813,~
% \lambda_4 \approx 29.521481 + \pi^2 \approx \boldsymbol{39.391085},~
% \lambda_5 \approx 31.912640 + \pi^2 \approx \boldsymbol{41.782244}.
% \)

% \textbf{1. Singularity Exponents and Problem Setup.} 
% Table 1 summarizes the leading singularity exponents \(\beta\) at the re-entrant corner for various coefficient combinations. It is observed that as the contrast between the coefficients increases---specifically when \(a_1\) is much larger than \(a_2\) and \(a_3\)---the singularity exponent \(\beta\) decreases significantly, dropping from \(0.6667\) for the homogeneous case \((1,1,1)\) to \(0.2388\) for the highly heterogeneous case \((20,2,1)\). Theoretically, the standard uniform finite element method converges at a rate bounded by \(O(h^{2\beta})\). Therefore, higher coefficient contrast directly introduces stronger singularities, which inherently limits the asymptotic convergence rate for standard \(h\)-refinement.

\subsection{Convergence behavior under \(h\)-refinement} 

Tables \ref{t2} to \ref{t5} present the computed eigenvalues and their respective convergence rates for the standard L-shaped domain \(\Omega^L\) via \(h\)-refinement with a fixed polynomial degree \(p=2\). 
The data clearly demonstrates a regularity-dependent convergence behavior. 
Modes with low regularity (such as \(\lambda_1\) and \(\lambda_3\)) are severely polluted by the corner singularity, resulting in highly degraded convergence rates. 
For instance, in the strongly heterogeneous case with \((\alpha_1, \alpha_2, \alpha_3) = (8,1,1)\), the convergence rate \(r_{1,h}\) of the first eigenvalue drops to less than \(0.75\). 
Conversely, for highly regular modes (such as  \(\lambda_4\)) under the same coefficient combinations, the singularity has less impact, and they exhibit near-optimal convergence rates stabilizing around \(4.0\). 
Additionally, it is evident that increasing the coefficient contrast %amplifies the absolute error and 
 deteriorates the convergence rates of the singular modes. 

Tables \ref{t6} and \ref{t7} list the results for the thick L-shaped domain \(\Omega^{tL}\). 
The convergence rates reported in these two tables, particularly for the singular modes (e.g., $\lambda_1$), are somewhat less accurate. 
This inaccuracy is primarily attributed to two reasons: 
the mesh refinement is not sufficiently fine, and the reference values are approximated using the results for \(p=15\)
  rather than exact analytical solutions.

\subsection{Super-convergence under \(p\)-refinement} 

Tables \ref{t8} to \ref{t11} display the eigenvalues obtained via \(p\)-refinement with  \((\alpha_1, \alpha_2, \alpha_3) = (1, 1, 1)\) and \((6, 1, 1)\). 
In contrast to the \(h\)-refinement presented in Tables  \ref{t2} to \ref{t6}, 
% where the convergence rates are severely bottlenecked by the low regularity at the re-entrant corner (dropping to as low as \(0.79\)), the \(p\)-refinement exhibits a remarkable superconvergence phenomenon. 
Specifically, under the uniform coefficient case \((1,1,1)\), 
the computed eigenvalue \(\lambda_{1,p}\), which represents the most singular mode, still achieves an equivalent algebraic convergence order of approximately \(2.5\) in both domains. 
Even under the high-contrast case \((6,1,1)\), the order for \(\lambda_1\) remains around \(2.0\). 
Meanwhile, the highly regular eigenvalues \(\lambda_2\) and \(\lambda_4\) exhibit exceptionally high convergence orders of approximately \(5.08\) to \(5.67\) (reaching nearly \(7.0\) under \((\alpha_1, \alpha_2, \alpha_3) = (6, 1, 1)\)). 
Most notably, the computed eigenvalue \(\lambda_3\) on both domains achieves machine precision  rapidly. 

% \vspace{1em}
% \textbf{4. Graphical Evidence and Thick-L Domain Analysis.} 
Figures \ref{fig1} and \ref{fig2} provide visual corroboration of the \(p\)-refinement convergence behavior for the two domains in semi-logarithmic plots. 
Specifically, for the uniform coefficient case \((\alpha_1, \alpha_2, \alpha_3) = (1,1,1)\), the error curve of \(\lambda_{3,p}\) exhibits an   exponential decay trajectory as \(p\) increases. 
In this case, the remaining eigenvalues \(\lambda_{1,p}, \lambda_{2,p}, \lambda_{4,p}, \lambda_{5,p}\) exhibit {algebraic convergence}, where the convergence rates for \(\lambda_{2,p}\) and \(\lambda_{4,p}\) are notably high. 
On the other hand, for the high-contrast case \((\alpha_1, \alpha_2, \alpha_3) = (6,1,1)\), all computed eigenvalues exhibit {algebraic convergence}. 
However, \(\lambda_{2,p}\) and \(\lambda_{4,p}\) still maintain remarkably high convergence rates. 
Furthermore, comparing the  L-shaped domain \(\Omega^L\) with the thick L-shaped domain \(\Omega^{tL}\) reveals that they share similar convergence behavior under both coefficient settings.% Although the thick-L domain yields different absolute eigenvalue magnitudes due to its distinct geometry, the \(p\)-refinement consistently yields exceptional exponential accuracy for \(\lambda_3\) in both cases.
% The results unequivocally indicate that \(p\)-refinement is vastly superior to \(h\)-refinement for eigenvalue problems involving geometric singularities and high-contrast discontinuous coefficients.

% \begin{table}[htbp]
%   \label{t1}\centering
%   \caption{Singularity exponents for different coefficient combinations.}
%   \vspace{2mm}
%   \begin{tabular}{ccccccc}
%   \hline
%   \((\alpha_1,\alpha_2,\alpha_3)\) & \((1, 1, 1)\) & \((3, 1, 1)\) & \((6, 1, 1)\) & \((8, 1, 1)\) & \((10, 1, 1)\) \\%& \((20, 2, 1)\) \\
%   \hline
%   $\beta$  & 0.6667 & 0.4601 & 0.3446 & 0.3025 & 0.2736\\% & 0.2388 \\
%   \hline
%   \end{tabular}
% \end{table}

\begin{table}[htbp]
  \centering
  \caption{Computed eigenvalues for \(\Omega^{L}\) with \((\alpha_1,\alpha_2,\alpha_3)=(1,1,1)\) by \(h\)-refinement with \(p=2\).}
  \label{t2}
  \begin{tabular}{ccccccccccc}
  \hline
  \(h\) & \(\lambda_{1,h}\) & \(r_{1,h}\) & \(\lambda_{2,h}\) & \(r_{2,h}\) & \(\lambda_{3,h}\) & \(r_{3,h}\) & \(\lambda_{4,h}\) & \(r_{4,h}\) & \(\lambda_{5,h}\) & \(r_{5,h}\) \\
  \hline
  1/4  & 9.7521 & --   & 15.3227 & --   & 20.03132 & --   & 30.2674 & --   & 32.9883 & --   \\
  1/8  & 9.6712 & 1.84 & 15.2084 & 3.49 & 19.76326 & 3.60 & 29.5836 & 3.58 & 32.0582 & 2.88 \\
  1/16 & 9.6512 & 1.46 & 15.1983 & 3.41 & 19.74090 & 3.83 & 29.5260 & 3.78 & 31.9458 & 2.13 \\
  1/32 & 9.6442 & 1.36 & 15.1974 & 2.82 & 19.73932 & 3.93 & 29.5218 & 3.82 & 31.9240 & 1.54 \\
  1/64 & 9.6415 & 1.33 & 15.1973 & 1.62 & 19.73922 & 3.95 & 29.5215 & 4.07 & 31.9170 & 1.38 \\
  \hline
  \end{tabular}
\end{table}

\begin{table}[htbp]
  \centering
  \caption{Computed eigenvalues for \(\Omega^{L}\) with \((\alpha_1,\alpha_2,\alpha_3)=(3,1,1)\) by \(h\)-refinement with \(p=2\).}
  \label{t3}
  \begin{tabular}{ccccccccccc}
  \hline
  \(h\) & \(\lambda_{1,h}\) & \(r_{1,h}\) & \(\lambda_{2,h}\) & \(r_{2,h}\) & \(\lambda_{3,h}\) & \(r_{3,h}\) & \(\lambda_{4,h}\) & \(r_{4,h}\) & \(\lambda_{5,h}\) & \(r_{5,h}\) \\
  \hline
  1/4  & 15.2825 & --   & 18.27146 & --   & 27.5557 & --   & 42.78830 & --   & 49.9748 & --   \\
  1/8  & 15.0656 & 1.76 & 18.08668 & 3.52 & 26.9849 & 2.26 & 41.26231 & 3.56 & 47.8723 & 3.43 \\
  1/16 & 15.0016 & 1.16 & 18.07058 & 3.71 & 26.8654 & 1.46 & 41.13322 & 3.77 & 47.6778 & 3.05 \\
  1/32 & 14.9729 & 0.96 & 18.06935 & 3.75 & 26.8221 & 1.04 & 41.12376 & 3.85 & 47.6543 & 1.83 \\
  1/64 & 14.9582 & --   & 18.06925 & --   & 26.8011 & --   & 41.12310 & --   & 47.6477 & --   \\
  \hline
  \end{tabular}
\end{table}

\begin{table}[htbp]
  \centering
  \caption{Computed eigenvalues for \(\Omega^{L}\) with \((\alpha_1,\alpha_2,\alpha_3)=(6,1,1)\) by \(h\)-refinement with \(p=2\).}
  \label{t4}
  \vspace{2mm}
  \begin{tabular}{ccccccccccc}
    \hline
  \(h\) & \(\lambda_{1,h}\) & \(r_{1,h}\) & \(\lambda_{2,h}\) & \(r_{2,h}\) & \(\lambda_{3,h}\) & \(r_{3,h}\) & \(\lambda_{4,h}\) & \(r_{4,h}\) & \(\lambda_{5,h}\) & \(r_{5,h}\) \\
  \hline
  1/4  & 17.7473 & --   & 19.13965 & --   & 36.3288 & --   & 47.8600 & --   & 51.1377 & --   \\
  1/8  & 17.5169 & 2.30 & 18.92681 & 3.54 & 35.0679 & 2.21 & 45.7419 & 3.58 & 48.8177 & 3.51 \\
  1/16 & 17.4701 & 1.23 & 18.90845 & 3.76 & 34.7961 & 1.28 & 45.5642 & 3.78 & 48.6142 & 3.47 \\
  1/32 & 17.4501 & 0.79 & 18.90710 & 3.87 & 34.6845 & 0.83 & 45.5513 & 3.90 & 48.5958 & 2.43 \\
  1/64 & 17.4385 & --   & 18.90701 & --   & 34.6214 & --   & 45.5505 & --   & 48.5924 & --   \\
  \hline
  \end{tabular}
\end{table}

\begin{table}[htbp]
  \centering
  \caption{Computed eigenvalues for \(\Omega^{L}\) with \((\alpha_1,\alpha_2,\alpha_3)=(8,1,1)\) by \(h\)-refinement with \(p=2\).}
  \label{t5}
  \begin{tabular}{ccccccccccc}
    \hline
    \(h\) & \(\lambda_{1,h}\) & \(r_{1,h}\) & \(\lambda_{2,h}\) & \(r_{2,h}\) & \(\lambda_{3,h}\) & \(r_{3,h}\) & \(\lambda_{4,h}\) & \(r_{4,h}\) & \(\lambda_{5,h}\) & \(r_{5,h}\) \\
    \hline
    1/4  & 18.3478 & --   & 19.3573 & --   & 40.5626 & --   & 49.0431 & --   & 51.3856 & --   \\
    1/8  & 18.1203 & 2.62 & 19.1375 & 3.53 & 38.9206 & 2.51 & 46.7948 & 3.57 & 49.0197 & 3.52 \\
    1/16 & 18.0832 & 1.41 & 19.1185 & 3.76 & 38.6318 & 1.42 & 46.6054 & 3.79 & 48.8135 & 3.58 \\
    1/32 & 18.0692 & 0.75 & 19.1171 & 3.81 & 38.5235 & 0.78 & 46.5917 & 3.93 & 48.7963 & 2.73 \\
    1/64 & 18.0609 & --   & 19.1170 & --   & 38.4606 & --   & 46.5908 & --   & 48.7937 & --   \\
    \hline
  \end{tabular}
\end{table}

\begin{table}[htbp]
  \caption{Computed eigenvalues for \(\Omega^{tL}\) with \((\alpha_1,\alpha_2,\alpha_3)=(1,1,1)\) by \(h\)-refinement with \(p=2\).}
  \label{t6}
  \centering
  \begin{tabular}{ccccccccccc}
  \hline
  \(h\) & \(\lambda_{1,h}\) & \(r_{1,h}\) & \(\lambda_{2,h}\) & \(r_{2,h}\) & \(\lambda_{3,h}\) & \(r_{3,h}\) & \(\lambda_{4,h}\) & \(r_{4,h}\) & \(\lambda_{5,h}\) & \(r_{5,h}\) \\
  \hline
  1/6  & 19.914 & --    & 25.645 & --    & 30.887 & --    & 41.619 & --    & 44.608 & --    \\
  1/8  & 19.675 & 3.11 & 25.272 & 3.61 & 30.052 & 3.68 & 40.177 & 3.62 & 42.846 & 3.39 \\
  1/10 & 19.595 & 2.94 & 25.157 & 3.69 & 29.800 & 3.76 & 39.734 & 3.71 & 42.282 & 3.39 \\
  1/12 & 19.561 & 2.75 & 25.112 & 3.75 & 29.704 & 3.81 & 39.564 & 3.77 & 42.056 & 3.31 \\
  1/14 & 19.544 & 2.55 & 25.092 & 3.78 & 29.662 & 3.85 & 39.487 & 3.81 & 41.949 & 3.19 \\
  1/16 & 19.535 & 2.37 & 25.082 & 3.80 & 29.640 & 3.87 & 39.448 & 3.85 & 41.894 & 3.05 \\
  \hline
  \end{tabular}%
\end{table}

\begin{table}[htbp]
  \caption{Computed eigenvalues for \(\Omega^{tL}\) with \((\alpha_1,\alpha_2,\alpha_3)=(6,1,1)\) by \(h\)-refinement with \(p=2\).}
  \label{t7}
  \centering
  \begin{tabular}{ccccccccccc}
  \hline
  \(h\) & \(\lambda_{1,h}\) & \(r_{1,h}\) & \(\lambda_{2,h}\) & \(r_{2,h}\) & \(\lambda_{3,h}\) & \(r_{3,h}\) & \(\lambda_{4,h}\) & \(r_{4,h}\) & \(\lambda_{5,h}\) & \(r_{5,h}\) \\
  \hline
  1/6  & 29.595 & --   & 30.002 & --   & 57.946 & --   & 60.905 & --   & 63.577 & --   \\
  1/8  & 28.925 & 3.52 & 29.307 & 4.30 & 55.321 & 3.95 & 57.922 & 4.18 & 60.404 & 4.14 \\
  1/10 & 28.717 & 3.52 & 29.093 & 3.91 & 54.471 & 3.31 & 56.980 & 3.48 & 59.396 & 3.50 \\
  1/12 & 28.636 & 3.46 & 29.011 & 3.68 & 54.128 & 3.21 & 56.611 & 3.67 & 59.000 & 3.52 \\
  1/14 & 28.599 & 3.32 & 28.974 & 3.56 & 53.966 & 3.17 & 56.444 & 3.85 & 58.820 & 3.76 \\
  1/16 & 28.580 & 3.18 & 28.955 & 3.43 & 53.879 & 3.05 & 56.359 & 3.69 & 58.728 & 3.57 \\
  \hline
  \end{tabular}%
\end{table}

    \begin{table}[htbp]
      \centering
      \caption{Computed  eigenvalues for $\Omega^{L}$ with $(\alpha_1,\alpha_2,\alpha_3)=(1,1,1)$ by $p$-refinement.}
      \label{t8}
      \begin{tabular}{cccccc}      
      \hline
      $p$ & $\lambda_{1,p}$ & $\lambda_{2,p}$ & $\lambda_{3,p}$ & $\lambda_{4,p}$ & $\lambda_{5,p}$ \\
      \hline
      5  & 9.6711 & 15.2022878 & 19.762456987509 & 29.6137762 & 32.1206 \\
      7  & 9.6535 & 15.1976759 & 19.739282474816 & 29.5222395 & 31.9485 \\
      9  & 9.6472 & 15.1973683 & 19.739208880455 & 29.5215308 & 31.9308 \\
      11 & 9.6443 & 15.1972941 & 19.739208802214 & 29.5214983 & 31.9238 \\
      13 & 9.6427 & 15.1972699 & 19.739208802179 & 29.5214884 & 31.9200 \\
      15 & 9.6418 & 15.1972605 & 19.739208802178 & 29.5214846 & 31.9177 \\
      \hline
      Rate&2.52&		  5.13&		 exponential& 5.67&		 		  2.52\\
      \hline
      % Ref. & 9.6397238000 & 15.1972519350 & 19.739208802178 & 29.5214811100 & 31.9126400000 \\
      Ref. & 9.6397 & 15.1972519& 19.739208802178 & 29.5214811 & 31.9126 \\
      \hline
      \end{tabular}
      \end{table}

      \begin{table}[htbp]
        \centering
        \caption{Computed eigenvalues for \(\Omega^{L}\) with \((\alpha_1,\alpha_2,\alpha_3)=(6,1,1)\) by \(p\)-refinement.}
        \label{t9}
        \begin{tabular}{cccccc}
        \hline
        \(p\) & \(\lambda_{1,p}\) & \(\lambda_{2,p}\) & \(\lambda_{3,p}\) & \(\lambda_{4,p}\) & \(\lambda_{5,p}\) \\
        \hline
        5  & 17.5146 & 18.924600537 & 35.056 & 45.8332234 & 49.00260 \\
        7  & 17.4811 & 18.907094465 & 34.854 & 45.5533655 & 48.60511 \\
        9  & 17.4667 & 18.907009005 & 34.774 & 45.5504568 & 48.59837 \\
        11 & 17.4571 & 18.907001863 & 34.722 & 45.5504215 & 48.59628 \\
        13 & 17.4504 & 18.906999963 & 34.686 & 45.5504150 & 48.59485 \\
        14 & 17.4478 & 18.906999575 & 34.671 & 45.5504136 & 48.59429 \\
        15 & 17.4455 & 18.906999344 & 34.659 & 45.5504128 & 48.59380 \\
        \hline
        Rate & 1.99 & 6.97 & 2.00 & 7.00 & 2.01 \\
        \hline
        \end{tabular}
      \end{table}
        
      \begin{table}[htbp]
        \centering
        \caption{Computed eigenvalues for \(\Omega^{tL}\) with \((\alpha_1,\alpha_2,\alpha_3)=(1,1,1)\) by \(p\)-refinement.}
        \label{t10}
        \begin{tabular}{cccccc}
        \hline
        \(p\) & \(\lambda_{1,p}\) & \(\lambda_{2,p}\) & \(\lambda_{3,p}\) & \(\lambda_{4,p}\) & \(\lambda_{5,p}\) \\
        \hline
        5  & 19.5581 & 25.135093 & 29.800456258866 & 39.8228434 & 42.5037 \\
        7  & 19.5236 & 25.067764 & 29.611413213868 & 39.4003922 & 41.8352 \\
        9  & 19.5169 & 25.066964 & 29.608825467735 & 39.3911966 & 41.8007 \\
        11 & 19.5140 & 25.066894 & 29.608813228464 & 39.3911013 & 41.7935 \\
        13 & 19.5124 & 25.066873 & 29.608813203294 & 39.3910921 & 41.7897 \\
        15 & 19.5115 & 25.066864 & 29.608813203268 & 39.3910887 & 41.7875 \\
        \hline
        Rate & 2.50 & 5.08 & exponential & 5.11 & 2.49 \\
        \hline
        Ref. & 19.50933 & 25.066856 & 29.608813203267 & 39.3910855 & 41.7822 \\
        \hline
        \end{tabular}
      \end{table}

      \begin{table}[htbp]
        \centering
        \caption{Computed eigenvalues for \(\Omega^{tL}\) with \((\alpha_1,\alpha_2,\alpha_3)=(6,1,1)\) by \(p\)-refinement.}
        \label{t11}
        \begin{tabular}{cccccc}
        \hline
        \(p\) & \(\lambda_{1,p}\) & \(\lambda_{2,p}\) & \(\lambda_{3,p}\) & \(\lambda_{4,p}\) & \(\lambda_{5,p}\) \\
        \hline
        5  & 28.71832 & 29.09740100 & 54.5339 & 57.1514852 & 59.29151 \\
        7  & 28.55360 & 28.93014298 & 53.7787 & 56.2669044 & 58.63056 \\
        9  & 28.54810 & 28.92799044 & 53.7277 & 56.2322450 & 58.58864 \\
        11 & 28.54588 & 28.92797489 & 53.7109 & 56.2318296 & 58.58642 \\
        13 & 28.54437 & 28.92797330 & 53.6996 & 56.2318222 & 58.58528 \\
        14 & 28.54378 & 28.92797298 & 53.6952 & 56.2318210 & 58.58484 \\
        15 & 28.54328 & 28.92797279 & 53.6915 & 56.2318203 & 58.58446 \\
        \hline
        Rate & 2.05 & 6.97 & 2.04 & 6.99 & 2.06 \\
        \hline
        \end{tabular}
      \end{table}

\begin{figure}
  \centering
  % \caption{Convergence curves of the first five eigenvalues for the thick L-shaped domain with $(a_1,a_2,a_3)=(6,1,1)$ by $p$-refinement.}
    \begin{minipage}{0.48\textwidth}
    \centering
    \includegraphics[width=\linewidth]{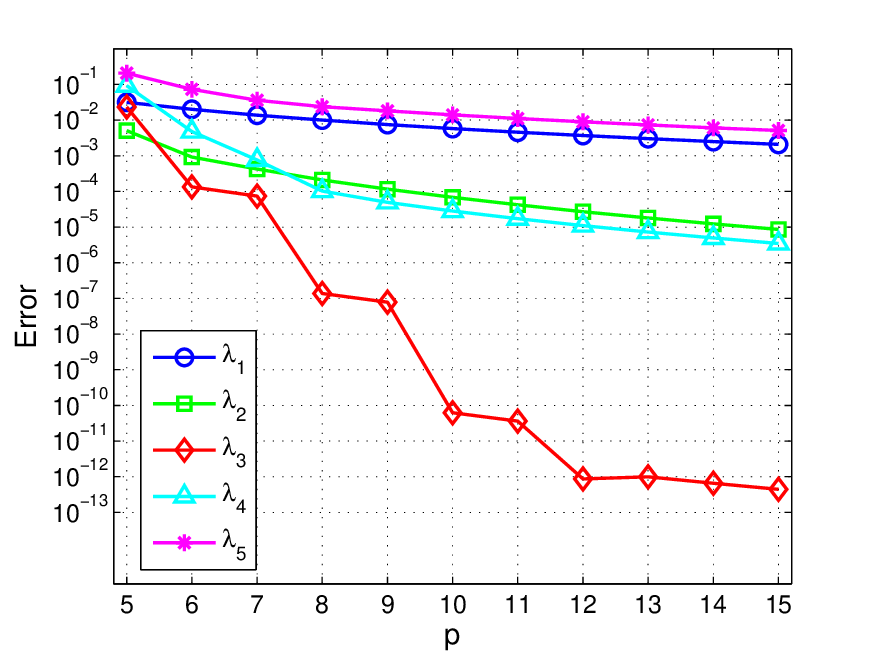}\\
  \end{minipage}
  \hfill
  \begin{minipage}{0.48\textwidth}
    \centering
    \includegraphics[width=\linewidth]{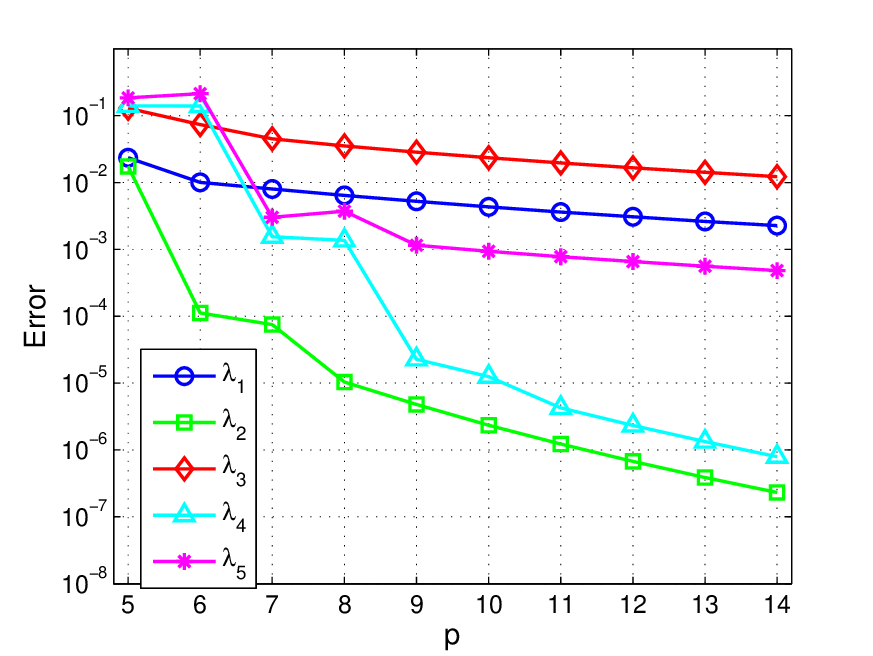}\\
  \end{minipage}
  \centering
  \caption{Convergence curves  for  L-shaped domain with $(\alpha_1,\alpha_2,\alpha_3)=(1,1,1)$ (left) and $(\alpha_1,\alpha_2,\alpha_3)=(6,1,1)$ (right) by $p$-refinement.}
   \label{fig1}
  \begin{minipage}{0.48\textwidth}
    \centering
    \includegraphics[width=\linewidth]{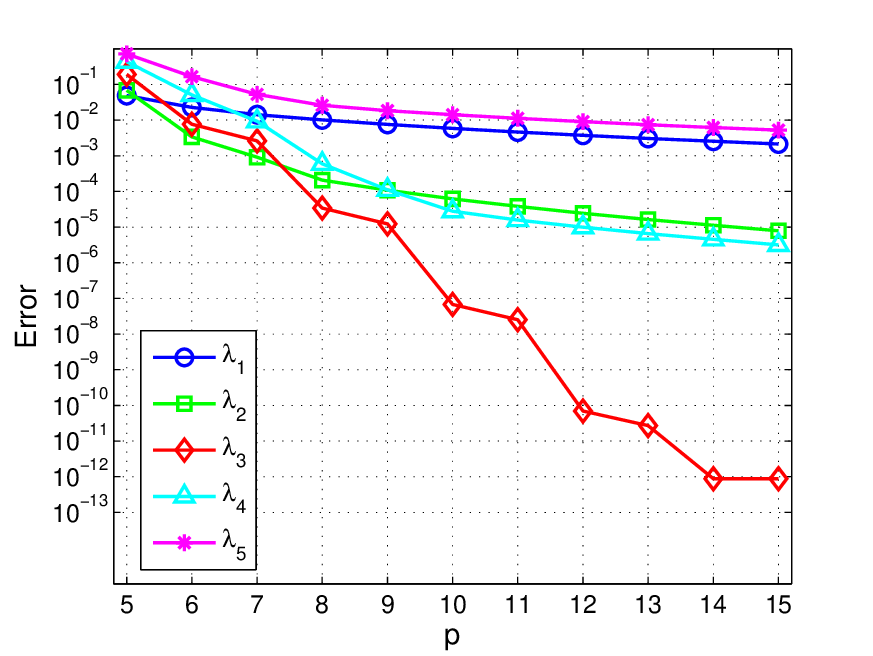}\\
  \end{minipage}
  \hfill
  \begin{minipage}{0.48\textwidth}
    \centering
    \includegraphics[width=\linewidth]{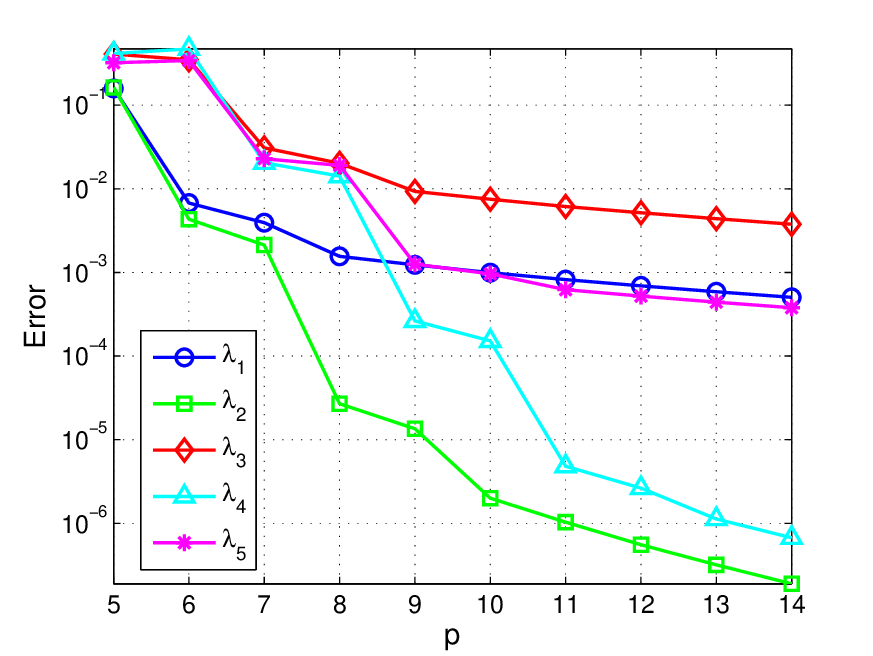}\\
  \end{minipage}
  \caption{Convergence curves  for thick  L-shaped domain with $(\alpha_1,\alpha_2,\alpha_3)=(1,1,1)$ (left) and $(\alpha_1,\alpha_2,\alpha_3)=(6,1,1)$ (right) by $p$-refinement.}
  \label{fig2}
\end{figure}

%%%%%%%%%%%%%%%%%  Bibliography  %%%%%%%%%%%%%%%%%%%%%%%%%%

}
\end{document}